\documentclass[11pt,a4paper]{article}
\usepackage[T1]{fontenc}
\usepackage[utf8]{inputenc}
\usepackage{lmodern,amsmath,amssymb,amsthm,mathtools}
\usepackage[margin=25mm]{geometry}
\usepackage{microtype,booktabs,longtable,array,tabularx,calc}
\usepackage{xcolor,tikz}
\newcommand{\revcolor}{}
\usetikzlibrary{arrows.meta,positioning}
\usepackage[numbers,sort&compress]{natbib}
\usepackage{hyperref}
\hypersetup{colorlinks=true,linkcolor=blue!40!black,citecolor=blue!40!black,
urlcolor=blue!40!black,pdftitle={Fractional Blocker Bounds and the Ohba Number of K3,b},
pdfauthor={Amir Khamseh and Soheil Salmani Safarpour},
pdfsubject={List colouring; Ohba number; fractional covering}}
\newtheorem{theorem}{Theorem}[section]
\newtheorem{lemma}[theorem]{Lemma}
\newtheorem{proposition}[theorem]{Proposition}

\theoremstyle{definition}

\theoremstyle{remark}
\newtheorem{remark}[theorem]{Remark}
\allowdisplaybreaks[2]
\title{Fractional Blocker Bounds and the Ohba Number of \(K_{3,b}\)}
\author{ Amir Khamseh\thanks{Prospective corresponding author.
Email: \href{mailto:khamseh@khu.ac.ir}{khamseh@khu.ac.ir}.
ORCID: \href{https://orcid.org/0000-0001-5077-634X}{0000-0001-5077-634X}.}
\and Soheil Salmani Safarpour\thanks{Email: \href{mailto:soheilsalmani@khu.ac.ir}{soheilsalmani@khu.ac.ir}.
ORCID: \href{https://orcid.org/0009-0001-3161-5679}{0009-0001-3161-5679}.}}
\date{\small Department of Mathematics, Kharazmi University, Tehran, Iran\\[4pt]
}
\begin{document}
\maketitle
\begin{abstract}
For an integer \(k\ge2\), consider the join of a \((k-2)\)-vertex clique
and three mutually nonadjacent vertices, with a set of exactly \(k\)
available colours at each vertex. A blocker is a \(k\)-element colour set;
it covers a proper colouring when it is contained in the set of colours
used. We prove that the fractional minimum weight of blockers covering
all distinct colouring ranges is at least \(k\lceil k/2\rceil\).
{\revcolor For every \(k\ge2\) there is an assignment, the extremal one of Cano
et al.~\cite{Cano2026} for \(k\ge3\), whose integral and fractional
minima both equal \(1+k\lceil k/2\rceil\); we determine its complete
set of ranges and hence its fractional optimum. Thus at most one unit
separates the universal lower bound from the smallest integral blocker
number.} An exact
extension criterion then gives
\(\tau_0(3,b)=\sqrt{2b}+O(1)\), where \(\tau_0(3,b)\) is the least
number of universal clique vertices that must be joined to \(K_{3,b}\)
to make its list chromatic number equal its chromatic number.
\end{abstract}
\medskip

\section{Introduction}\label{sec:introduction}

\subsection{Problem and results in brief}\label{sec:problem-in-brief}
List colouring asks whether local sets of allowed colours admit a
proper vertex colouring. A graph is \emph{chromatic-choosable} if its
list chromatic number equals its chromatic number. By Ohba's theorem,
joining any graph to a sufficiently large complete graph makes it
chromatic-choosable; the least size of such a clique is the
\emph{Ohba number} of the graph. The question studied here is how many
vertices of a universal clique are needed for the complete bipartite
graph \(K_{3,b}\), that is, the value \(\tau_0(3,b)\).

The paper reduces this question to a covering problem on a small
\emph{core} graph: a clique of \(k-2\) vertices joined to three
mutually nonadjacent vertices, each with a list of exactly \(k\)
colours. For every such list assignment we bound from below the
fractional number of \(k\)-element colour sets (\emph{blockers}) needed to
meet every possible set of colours used by a proper colouring. We prove
that this number is at least \(k\lceil k/2\rceil\), exhibit an assignment
for which the integral and fractional minima equal
\(1+k\lceil k/2\rceil\), and deduce
\(\tau_0(3,b)=\sqrt{2b}+O(1)\). Precise statements are given in
Section~\ref{sec:principal-statements}.

\subsection{Background and related work}\label{sec:background}
Ohba \cite{Ohba2002} established eventual chromatic-choosability under
joins with complete graphs. The Ohba-number terminology was developed
by Allagan and Johnson \cite{Allagan2009,AllaganJohnson2015}; Cano
et al.~\cite{Cano2026} study it for complete bipartite graphs and
introduce the generalized parameters. In particular, they determine
\(\tau_0(2,b)=\lfloor\sqrt b\rfloor-1\) for \(b\ge2\), obtain
\(\Omega(\sqrt b)\) lower bounds for fixed larger parts in the ordinary
case, and ask in Question~14 whether the more general growth orders
are sharp. We examine only \(a=3,\sigma=0\).

The range-counting approach has predecessors in
\cite{Gravier2003,Allagan2009,AllaganJohnson2015}. Their stated
quadratic sufficient thresholds for a part of size two do not supply
the universal \(k\)-list result on the present core. The Ohba theorem
\cite{NoelReedWu2015} gives
\(\tau_0(3,b)\le\max\{0,b-2\}\): for the join in question its order
is \(t+b+3\), so the condition \(|V|\le2\chi+1\) becomes
\(t+b+3\le2(t+2)+1\), or \(t\ge b-2\).
The bound
\[
\chi_\ell(G)\le\max\{\chi(G),
\lceil(|V(G)|+\chi(G)-1)/3\rceil\}
\]
of \cite[Theorem~1.3]{NoelWest2015} gives the same sufficient condition
here, since \(\lceil(2t+b+4)/3\rceil\le t+2\) is equivalent to
\(t\ge b-2\).
Our main assertion is the complementary universal sufficient statement
\(b<f(t+2)\) for chromatic-choosability, obtained from
\(\tau^*(L)\ge f(k)\) for every core assignment. {\revcolor The
obstruction at \(b=f(k)+1\) is due to \cite{Cano2026}: for \(k\ge3\) it
is the extremal family of \cite[Theorems~8--9]{Cano2026}, which is the
assignment \eqref{eq:extremal-parameters} below, and its threshold
substitution is calculated in
Section~\ref{sec:integer-thresholds-and-asymptotics}. What is new here
is (i)~Theorem~\ref{thm:global}, that no exact-\(k\) assignment has
fractional value below \(f(k)\), and (ii)~the determination, in
\eqref{eq:extremal-range-family}--\eqref{eq:extremal-cover-value}, of the
fractional optimum for this family: its \(k\)-ranges are forced
blockers, so \(\tau^*=\kappa=1+f(k)\). }


\subsection{Organization of the paper}\label{sec:organization}
Section~\ref{sec:preliminaries} fixes definitions and notation and proves
the elementary covering facts used throughout. Section~\ref{sec:main-results}
states the main results. Section~\ref{sec:counting-tools} collects two general tools: a
pair-range counting lemma and a shifting lemma for unions of
representative-set families. Section~\ref{sec:dense-three-block-packing}
proves the dense three-block packing theorem. Section~\ref{sec:overlap-cases} treats lists according to how many
pairs of independent lists intersect (none or one, two, three).
Section~\ref{sec:global-fractional-bound} assembles these cases into the global
lower bound. Section~\ref{sec:upper-and-transfer} gives the matching
upper family, the exact transfer from blockers to the Ohba number, and the
asymptotics. Section~\ref{sec:boundaries-and-open-exact-questions} lists
what remains open. 

\section{Preliminaries}\label{sec:preliminaries}
\subsection{Conventions, graphs, and Ohba parameters}\label{sec:notation}
\subsubsection*{Set conventions and scope}
All sets and graphs in this paper are finite. Write
\(\mathbb Z_{\ge0}=\{0,1,2,\ldots\}\), \([n]=\{1,\ldots,n\}\) for
\(n\ge1\), and \([0]=\varnothing\). For a finite set \(P\),
\(\binom Pj\) is its family of \(j\)-element subsets; \(\binom nj\)
is their number when \(|P|=n\), and is zero if \(j>n\).
The symbols \(\lfloor x\rfloor\) and \(\lceil x\rceil\) denote integer
rounding down and up. We use \(\dot\cup\) for disjoint union and the
abbreviation \(S-x+y=(S\setminus\{x\})\cup\{y\}\). An empty sum is zero.
A family of sets is always a family of distinct sets unless explicitly
stated otherwise. A representation of a set is not a separate member
of that family. Proof-local variables are quantified again at their
first use; their scopes do not extend beyond the stated proof or case.

\subsubsection*{Graphs, list assignments, and colourings}
A graph \(G=(V(G),E(G))\) is simple and undirected. For
\(T\subseteq V(G)\), \(G[T]\) is the induced subgraph on \(T\).
Let \(K_n\) be the complete graph on \(n\) vertices,
\(\overline{K_n}\) the edgeless graph on \(n\) vertices, and \(K_0\)
the graph with no vertices. For vertex-disjoint graphs \(G,H\), their
\emph{join} \(G\vee H\) consists of both graphs and all edges with one
end in each. Thus \(K_0\vee G=G\). For positive integers \(a,b\),
\(K_{a,b}=\overline{K_a}\vee\overline{K_b}\). The notation \(K_n-e\)
means a complete graph with one specified edge removed; its two
nonadjacent vertices will be called terminals.

A proper colouring is a map \(\varphi:V(G)\to P\), for some set of
colours \(P\), such that \(\varphi(v)\ne\varphi(w)\) on every edge
\(vw\). Its range is the set \(\varphi(V(G))\). The chromatic number
\(\chi(G)\) is the smallest possible range size. A \emph{list assignment}
\(L\) gives each vertex a finite set \(L(v)\) of permitted colours.
A proper \(L\)-colouring additionally satisfies \(\varphi(v)\in L(v)\)
for every vertex. Colours are labels and carry no fixed numerical value.
An \emph{exact-\(k\) assignment} has \(|L(v)|=k\) at every vertex;
an at-least-\(k\) assignment has \(|L(v)|\ge k\).
The graph is \(k\)-choosable if every exact-\(k\) assignment has a proper
list colouring. Equivalently every at-least-\(k\) assignment does:
shrink each list independently to a \(k\)-subset and colour from those
subsets. The list chromatic number, or choice number, is
\[
\chi_\ell(G)=\min\{k\ge1:G\text{ is }k\text{-choosable}\}.
\]
Identical lists show \(\chi_\ell(G)\ge\chi(G)\). The graph is
\emph{chromatic-choosable} when equality holds. In particular, for all integers \(t\ge0\) and \(b\ge1\),
\[
\chi(K_t\vee K_{3,b})=t+2
\le \chi_\ell(K_t\vee K_{3,b}).
\]
Equality holds precisely when
\(K_t\vee K_{3,b}\) is \((t+2)\)-choosable.

\subsubsection*{Ordinary and generalized Ohba parameters}
Following the Ohba-number framework of
\cite{Ohba2002,AllaganJohnson2015,Cano2026}, set
\[
\tau_0(G)=\min\{t\in\mathbb Z_{\ge0}:
 \chi_\ell(K_t\vee G)=\chi(K_t\vee G)\},\qquad
\tau_0(a,b)=\tau_0(K_{a,b}).
\]
This minimum exists: \(\chi(K_t\vee G)=t+\chi(G)\), and the Ohba
theorem \cite{NoelReedWu2015} makes the join chromatic-choosable once
\(t+|V(G)|\le2(t+\chi(G))+1\).
For an integer \(\sigma\ge0\), the generalized parameter introduced
in \cite{Cano2026} is
\[
\tau_\sigma(G)=\min\{t\in\mathbb Z_{\ge0}:
 \chi_\ell(K_t\vee G)-\chi(K_t\vee G)\le\sigma\},
\qquad \tau_\sigma(a,b)=\tau_\sigma(K_{a,b}).
\]
The symbol \(\sigma\) here is the parameter denoted \(s\) in
\cite{Cano2026}; the occupation variable \(s\) below is unrelated.
Only \(\sigma=0\) and \(a=3\) are treated by the main theorems.

\subsubsection*{Asymptotic conventions}
As \(b\to\infty\), \(g(b)=O(1)\) means that \(|g(b)|\) is eventually
bounded by a constant independent of \(b\). For eventually nonnegative
functions, \(g(b)=\Theta(h(b))\) means two positive constant multiples
of \(h\) bound \(g\) above and below eventually; \(g=\Omega(h)\)
asserts only the lower bound. Other graph parameters are fixed when
these notations are used.

\subsection{Core lists, ranges, blockers, and fractional covers}\label{sec:core-and-blockers}
\subsubsection*{Core lists and distinct colour ranges}
Throughout the main problem \(k\ge2\), \(r=k-2\), and
\[
Q_k=K_r\vee\overline{K_3}.
\]
The core has \(k+1\) vertices and chromatic number \(r+1=k-1\).
Its clique vertices have lists \(C_1,\ldots,C_r\); its independent
vertices, numbered \(1,2,3\), have lists \(X_1,X_2,X_3\).
These are exact \(k\)-sets unless a restriction is explicitly stated.
Define
\[
\mathcal P=\bigcup_{i=1}^r C_i\ \cup\ \bigcup_{j=1}^3X_j,
\qquad \Omega=X_1\cup X_2\cup X_3,\qquad N=|\Omega|.
\]
A colour in \(\mathcal P\setminus\Omega\) is an external clique colour;
such colours are allowed. The notation is reused for an explicitly
restricted terminal system, without deleting colours from any clique
row. Let
\[
\mathcal R(L)=\{\varphi(V(Q_k)):\varphi\text{ is a proper }L\text{-colouring}\},
\qquad \mathcal U(L)=\{R\in\mathcal R(L):|R|=k\}.
\]
We abbreviate \(\mathcal U(L)\) to \(\mathcal U\) when \(L\) is fixed.
The clique uses \(r\) distinct colours disjoint from all independent
colours. Hence range sizes are among \(k-1,k,k+1\). Distinct colourings
with the same set of colours contribute just one range.

\subsubsection*{Blockers and the fractional primal and dual}
Write \(\mathcal B_k=\binom{\mathcal P}{k}\). A \emph{blocker} is
\(H\in\mathcal B_k\); it covers a range \(R\) precisely when
\(H\subseteq R\). A blocker cover is a family \(\mathcal D\subseteq
\mathcal B_k\) covering all ranges. Define
\begin{equation}\label{eq:integral-cover-definition}
\kappa(L)=\min\{\,|\mathcal D|:\mathcal D\subseteq\mathcal B_k,
 \ \forall R\in\mathcal R(L)\ \exists H\in\mathcal D\ (H\subseteq R)\,\}.
\end{equation}
An infeasible cover has value \(+\infty\). The fractional primal is
\begin{equation}\label{eq:fractional-primal}
\begin{aligned}
\tau^*(L)=\min\quad&\sum_{H\in\mathcal B_k}x_H\\
\text{subject to}\quad&x_H\ge0\quad(H\in\mathcal B_k),\\
&\sum_{\substack{H\in\mathcal B_k\\H\subseteq R}}x_H\ge1
       \quad(R\in\mathcal R(L)).
\end{aligned}
\end{equation}
Its value is \(+\infty\) when infeasible. The dual range-packing problem is
\begin{equation}\label{eq:fractional-dual}
\begin{aligned}
\sup\quad&\sum_{R\in\mathcal R(L)}y_R\\
\text{subject to}\quad&y_R\ge0\quad(R\in\mathcal R(L)),\\
&\sum_{\substack{R\in\mathcal R(L)\\H\subseteq R}}y_R\le1
       \quad(H\in\mathcal B_k).
\end{aligned}
\end{equation}
A feasible dual vector is a \emph{fractional packing}; its total weight
is its mass. Empty constraint sums use the convention stated above.
These finite covering formulations are classical; see
\cite{Lovasz1975}. Only weak duality, proved below, is required here.

For integers \(k\ge2\), write
\[
f(k)=k\lceil k/2\rceil,\qquad m=\lfloor k/2\rfloor,
\qquad h=\lceil k/2\rceil.
\]
The function \(f(k)\) is not the graph invariant denoted \(f(G)\) in
\cite{Gravier2003}. For \(t\ge0\), define
\[
\kappa_t=\min\{\kappa(L):L\text{ is an exact-}(t+2)
 \text{ assignment on }Q_{t+2}\}.
\]
Finite attainment of this minimum is proved in
Section~\ref{sec:transfer-and-existence-of-the-minimum}; no a priori
bound on the palette size is assumed.

\subsection{Matchings and transversal matroids}\label{sec:matroid-prelim}
\subsubsection*{Representative sets}
A row system \((T_1,\ldots,T_q)\) is an indexed family of colour sets.
An SDR (system of distinct representatives) is a choice of distinct
\(c_i\in T_i\), one for every row. Its range is \(\{c_1,\ldots,c_q\}\).
A partial SDR uses a subset of the rows. Hall's theorem
\cite{Hall1935} says that a full SDR exists exactly when
\(\bigl|\bigcup_{i\in I}T_i\bigr|\ge|I|\) for every
\(I\subseteq[q]\), including the empty set.

The sets that are partial SDR ranges form the independent sets of the
\emph{transversal matroid} of the rows \cite{BrualdiScrimger1968}.
For a finite matroid, a basis is a maximal independent set, the rank
is the common size of its bases, a loop is an element in no independent
singleton, and a coloop is an element in every basis. Restriction to a
subset keeps just the independent sets contained in that subset.
The dual matroid has as bases the complements, in the ground set,
of the original bases. The basis exchange property says that for bases
\(B_1,B_2\) and \(x\in B_1\setminus B_2\), some
\(y\in B_2\setminus B_1\) makes \(B_1-x+y\) a basis.
For row systems this follows by alternating paths in their bipartite
matching graph. In a rank-two matroid, nonloops are partitioned into
parallel classes; two distinct nonloops are in the same class precisely
when their pair is not a basis. The required rank-two description is
also derived directly in the dense proof. No strong base-orderability
result is used; \cite{BoninSavitsky2016} gives context for that stronger
classical property.
For the clique rows a basis is a full SDR range of size \(r\), and the
rank is \(r\): greedy selection succeeds because each row has \(k>r-1\)
colours. When \(r=0\) the empty set is the unique clique basis.

\subsection{Elementary covering and matching consequences}\label{sec:covering-preliminaries}
The core always has a proper list colouring. Indeed, greedily choose
distinct representatives of its \(r\) clique rows. Each independent
list then retains at least \(k-r=2\) colours, so any choice from each
remaining list gives a proper colouring. If a range has fewer than
\(k\) colours, no blocker is contained in it, and the corresponding
constraint in \eqref{eq:fractional-primal} is \(0\ge1\). Thus both covering values are
infinite. Conversely, if all ranges have at least \(k\) colours, the
finite family \(\mathcal B_k\) covers every range.

For feasible vectors \(x,y\) in \eqref{eq:fractional-primal}--\eqref{eq:fractional-dual}, finiteness
allows interchange of sums and gives
\[
\sum_Ry_R\le\sum_Ry_R\sum_{H\subseteq R}x_H
=\sum_Hx_H\sum_{R\supseteq H}y_R\le\sum_Hx_H.
\]
This is weak duality. Indicator weights of an integral cover give a
fractional cover, hence \(\kappa(L)\ge\tau^*(L)\), including the
infeasible case. Each \(R\in\mathcal U\) has only one contained
\(k\)-blocker, namely itself, so \(x_R\ge1\). Equivalently, unit
dual weight on every member of \(\mathcal U\), and zero elsewhere,
is feasible. Consequently
\begin{equation}\label{eq:forced-ranges}
\tau^*(L)\ge|\mathcal U|.
\end{equation}
Finally, restricting an independent list produces a subfamily of
original colouring ranges. A feasible packing on that subfamily
extends by zero on all other ranges in the \emph{original} blocker
universe. Any original blocker containing a removed palette colour
belongs to none of the selected ranges. No clique row is shortened,
and no general monotonicity of \(\tau^*\) under shifting is assumed.

\section{Main Results}\label{sec:main-results}
\subsection{Principal statements}\label{sec:principal-statements}
\begin{theorem}[]\label{thm:global}
Let \(Q_k=K_{k-2}\vee\overline{K_3}\). For every integer
\(k\ge2\) and every exact-\(k\) list assignment \(L\) on \(Q_k\),
\[
\kappa(L)\ge\tau^*(L)\ge f(k):=k\lceil k/2\rceil.
\]
\end{theorem}

\begin{theorem}[]\label{thm:transfer}
Let \(t\in\mathbb Z_{\ge0}\), \(b\ge1\) be integers, and let \(\kappa_t=\min_L\kappa(L)\), where \(L\) ranges over
exact-\((t+2)\) assignments on \(Q_{t+2}\), and infinite values are
allowed. Then \[
f(t+2)\le\kappa_t\le f(t+2)+1,
\qquad
K_t\vee K_{3,b}\text{ is }(t+2)\text{-choosable}\iff b<\kappa_t.
\] In particular, for \(b\ge9\), \begin{equation}\label{eq:ohba-closed-form}
\lfloor\sqrt{2b-2}\rfloor-2
\le\tau_0(3,b)\le\lfloor\sqrt{2b}\rfloor-1.
\end{equation}
\end{theorem}

\section{Counting Tools}\label{sec:counting-tools}

\begin{lemma}[]\label{lem:pair}
For an integer \(n\ge2\), in \(K_n-e\) give the two nonadjacent vertices
disjoint lists \(M_1,M_2\), with \(|M_1|=b_0\ge1\), \(|M_2|=q_0\ge n\); give each of
the other \(n-2\) vertices a list of size at least \(n\). There are at
least \(b_0q_0\) distinct proper colouring ranges, all of size \(n\).
\end{lemma}

\begin{proof}
Induct on \(n\). Because the terminal lists are disjoint and every
other vertex is adjacent to every vertex, every proper range has
exactly \(n\) colours. For \(n=2\), a pair identifies its unique member
from each terminal list, giving \(b_0q_0\) distinct ranges. If a
clique row contains a colour \(\alpha\notin M_1\), colour that vertex
\(\alpha\) and remove \(\alpha\) from all other lists. Induction yields
\(b_0q_0\) ranges containing \(\alpha\) when \(\alpha\notin M_2\), and
\(b_0(q_0-1)\) when \(\alpha\in M_2\). Here the remaining clique lists have
size at least \(n-1\), and the large terminal has size at least \(n-1\).

In the latter case choose \(d_0\in M_1\). The original \(n-2\) clique
rows, after deleting \(\alpha,d_0\), admit a distinct-representative set
\(S\), by greedy choice. Put \[
\beta=|M_1\setminus S|,\qquad
\gamma=|(M_2\setminus\{\alpha\})\setminus S|.
\] Then \(\beta,\gamma\ge1\) and \(\beta+\gamma\ge b_0+q_0-1-(n-2)\ge b_0+1\),
so \(\beta\gamma\ge\beta+\gamma-1\ge b_0\). The \(\beta\gamma\) sets
\(S\cup\{d,z\}\), for \(d\in M_1\setminus S\) and
\(z\in M_2\setminus(S\cup\{\alpha\})\), are distinct: disjointness of
\(M_1,M_2\) recovers the two added colours. They avoid \(\alpha\),
completing this induction branch: the ranges containing
\(\alpha\) and those avoiding it are disjoint, and their counts sum
to \(b_0(q_0-1)+b_0=b_0q_0\).
The greedy SDR just used has \(n-2\) rows, each with at least
\(n-2\) colours after two deletions. Moreover, its avoidance of
\(d_0\) gives \(\beta\ge1\), and
\(q_0-1-(n-2)\ge1\) gives \(\gamma\ge1\).
The product estimate is the identity
\(\beta\gamma-(\beta+\gamma-1)=(\beta-1)(\gamma-1)\ge0\).

The complementary case is that every clique row is contained in \(M_1\). Then \(b_0\ge n\).
There are at least \(n!/2\) ordered distinct choices for the clique,
followed by at least \(b_0-n+2\) choices for the \(M_1\)-terminal. A set of
\(n-1\) colours accounts for at most \((n-1)!\) such choices. Hence
there are at least \[
\frac{n(b_0-n+2)}2\ge b_0
\] sets on these vertices; the inequality is equivalent to
\((n-2)(b_0-n)\ge0\). The ordered clique choices are at least
\(n(n-1)\cdots3=n!/2\), and each allows at least \(b_0-n+2\)
terminal choices. For a fixed resulting \((n-1)\)-set, at most
\((n-1)!\) assignments of its colours to those vertices are possible;
this is a multiplicity bound, not an assertion of unique representation.
Adding any of the \(q_0\) colours of the disjoint set \(M_2\) gives
\(b_0q_0\) ranges, with the added colour and the original set both
recoverable from the range. This also covers the boundary \(n=3\). \end{proof}

Equality occurs for \(n=2\), and for arbitrary \(n\) when \(q_0=n\) and
every clique row is \(M_2\): the ranges are \(M_2\setminus\{z\}\cup\{d\}\).
We do not require or assert a classification of all equality
presentations.

\subsection{Mergers, atoms, and compression: notation}\label{sec:merger-notation}

Suppose the independent triple intersection is empty. A colouring
with exactly two independent colours uses one colour twice. Merging
the corresponding pair of independent vertices replaces their two
rows by their intersection. If \(\{i,j,\ell\}=[3]\), its SDR system is
\((C_1,\ldots,C_r,X_i\cap X_j,X_\ell)\). The terminal rows are
disjoint, and a full SDR has \(k\) colours. Thus \(\mathcal U\) is the
union of these merger range families. A range may admit more than one
merger representation; union always means set union.

For one overlap write \(D=X_1\cap X_2\) and \(\rho=|D|\).
For two overlaps also write \(E=X_2\cap X_3\), after relabelling so
\(X_1\cap X_3=\varnothing\). In the two-chain count let
\(\Lambda=X_1\), \(Z=X_3\), and more generally let
\(D'\subseteq\Lambda,E'\subseteq Z\) be fixed nonempty witnesses.
An ordering of a \(k\)-set gives prefixes \(\Lambda_j,Z_j\) of size
\(j\), for \(0\le j\le k\), with zero prefix empty.
The canonical clique rows in that argument are
\(C_i=\Lambda_{s_i}\cup Z_{k-s_i}\), \(0\le s_i\le k\).

For three overlaps define the six pairwise disjoint atoms
\[
A=X_1\cap X_2,\quad B=X_2\cap X_3,\quad C=X_1\cap X_3,
\qquad P_i=X_i\setminus\bigcup_{j\ne i}X_j.
\]
Set \(\alpha=|A|,\beta=|B|,\theta=|C|\). Then
\(X_1=A\dot\cup C\dot\cup P_1\),
\(X_2=A\dot\cup B\dot\cup P_2\), and
\(X_3=B\dot\cup C\dot\cup P_3\). The private atoms can be empty;
\(\alpha+\theta,\alpha+\beta,\beta+\theta\le k\), and
\(N=3k-\alpha-\beta-\theta\).
The three merger systems have terminal pairs
\((A,X_3),(B,X_1),(C,X_2)\). Choose anchors
\(d\in A,e\in B,\zeta\in C\), and set \(T=\{d,e,\zeta\}\).
Numbering the six terminals \(A,X_3,B,X_1,C,X_2\), a colour's
\emph{signature} is the subset of \([6]\) of terminals containing it.

For distinct colours \(u,v\), the row shift \(S_{uv}\) replaces \(v\)
by \(u\) in a row exactly when the row contains \(v\) but not \(u\).
For a set family \(\mathcal F\), the set-family shift
\(\Delta_{uv}\mathcal F\) replaces \(R\) by \(R-v+u\) exactly when
\(v\in R,u\notin R\), and \(R-v+u\notin\mathcal F\).
This shift preserves cardinality \cite{Frankl1987}. A terminal row
\(T_0\) is fixed exactly when \(v\in T_0\Rightarrow u\in T_0\);
for all six terminals this is signature inclusion. Compression means
repeating specified admissible shifts until no row changes. The
termination proof uses a finite total order and the strictly decreasing
sum of colour ranks. The union of full SDR range families is written
\(\mathcal F\) before row shifts and \(\mathcal F'\) afterwards.

The constructive two-chain proof uses an SDR \(c_1,\ldots,c_r\)
avoiding its first terminal colours \(d,e\), the set
\(R_0=\{c_1,\ldots,c_r,d,e\}\), and unused sets
\(\Lambda_{\mathrm{out}}=\Lambda\setminus R_0,Z_{\mathrm{out}}=Z\setminus R_0\).
In that proof only, \(m=|\Lambda_{\mathrm{out}}|,n=|Z_{\mathrm{out}}|\), while \(x,y\)
count pure \(Z\)- and pure \(\Lambda\)-rows, and \(u_0,v_0\) are fixed
unused colours. The three-anchor proof instead uses an SDR
\(S_{\rm a}=\{c_i\}\) outside \(T\),
\(W_{\rm a}=S_{\rm a}\cup T\), or a common clique row \(J\).
There \(g\in T\) is the overlap anchor opposite a selected independent
vertex, and \(h_i\in(C_i\cap T)\setminus\{g\}\) is a replacement
anchor. These local choices are justified when constructed.

\subsection{Shifting a union of SDR families}\label{sec:shifting-a-union-of-sdr-families}

For two distinct colours \(u,v\), the row shift \(S_{uv}\) replaces
\(v\) by \(u\) if \(v\) is present and \(u\) absent. On a family
\(\mathcal F\) of sets, the usual cardinality-preserving shift (see \cite{Frankl1987} for the classical set-family technique) \(\Delta_{uv}\) moves a set
\(R\) to \(R-v+u\) only when \(v\in R,u\notin R\) and the destination is
not already in \(\mathcal F\).

\begin{lemma}[]\label{lem:shift}
For distinct colours \(u,v\), let \(\mathcal F\) be the union of full SDR range families of
any finite collection of equally long row systems. Shift every row of
every system. For the new union \(\mathcal F'\), \begin{equation}\label{eq:simultaneous-shift}
\mathcal F'\subseteq\Delta_{uv}\mathcal F,\qquad |\mathcal F'|\le|\mathcal F|.
\end{equation}
\end{lemma}

\begin{proof}
Select one new SDR. If neither \(u\) nor \(v\) occurs, it is an
old SDR. If only \(u\) occurs, either it is old, or replacing its owner
by \(v\) gives an old preimage; in either event its range belongs to
\(\Delta_{uv}\mathcal F\). If only \(v\) occurs, its owner's row
contained both colours before the shift; both the given range and its
\(u\)-replacement are old, so the shift retains the range. If both occur
and the owner of \(u\) did not formerly contain \(u\), that row
contained \(v\), while the owner of \(v\) formerly contained both;
interchange the two owners. This gives an old SDR with the same range.
Sets containing both colours are never moved. All reconstructions take
place in the selected system; hence they apply to the union, rather than
merely giving separate inequalities. The ordinary family shift
preserves cardinality because it exchanges an occupied set with its
unoccupied destination in each two-set orbit; it never merges the
two occupied members of an orbit. Thus the inclusion proves the
cardinality inequality even when a range has several old merger
representations. \end{proof}

A terminal row \(T\) is fixed by \(v\to u\) exactly when \begin{equation}\label{eq:frozen-terminal}
v\in T\Longrightarrow u\in T.
\end{equation} We shall shift clique rows while \eqref{eq:frozen-terminal} fixes every terminal in the
relevant union of systems.

\section{Dense Three-Block Packing}
First, a local packing on a \(k\)-set reduces the theorem to finding a deletion graph with a large width score. Second, a lexicographically chosen matching creates closed row sets with controlled omissions. Third, exchange and saturation turn those row sets into deletion edges. The remaining subsections cover disjoint parameter regions; they verify the resulting scores by explicit integer inequalities.
\label{sec:dense-three-block-packing}

\begin{samepage}
\begin{theorem}[]\label{thm:dense}
Let \(p,k\) be integers and let \(A_1,A_2,A_3\) be pairwise disjoint, of sizes
\(p,k,k\), where \begin{equation}\label{eq:dense-domain}
1\le p<k<2p.
\end{equation} Give the \(r=k-2\) clique vertices arbitrary exact-\(k\) lists. Give
the independent vertices the three blocks. There is a feasible
fractional packing of ranges against \(k\)-element blockers with total
weight at least \(pk\).
\end{theorem}
\end{samepage}

\noindent Temporary small independent lists (of size \(p<k\)) are used only in this
section. The proof of Theorem~\ref{thm:dense} occupies
Sections~\ref{sec:packings-on-a-k-element-set}--\ref{sec:the-cases-ple5} and is completed at the end of the last of them.

\subsection{Notation and directed reachability}\label{sec:dense-notation}
The dense theorem alone permits independent lists of sizes \(p,k,k\),
written \(A_1,A_2,A_3\), pairwise disjoint, with
\(1\le p<k<2p\); the clique rows still have size exactly \(k\).
For a \(k\)-set \(K\) in the palette, its \emph{deletion graph}
\(G_K\) has vertex set \(K\); the edge \(uv\) is present exactly when
\(K\setminus\{u,v\}\) is a clique basis. Set
\(e_K=|E(G_K)|\), \(n_i=|A_i\setminus K|\).
If \(n_\nu=0\), write
\[
Z_\nu=\{z\in K:\exists w\in A_\nu\cap(K\setminus\{z\}),
                       \ wz\in E(G_K)\}.
\]
For positive widths define
\[
D_K=\max\{n_1,n_2,n_3,\max_{T'\in\binom K3}|E(G_K[T'])|\},
\qquad \gamma_K=\frac{e_Kn_1n_2n_3}{D_K}.
\]
If exactly one width \(n_\nu\) is zero and \(\{i,j,\nu\}=[3]\),
define \(\gamma_{2,K}=|Z_\nu|n_in_j/\max(n_i,n_j,2)\).
The score \(\mathrm{SPC}\) is the maximum of zero and these applicable
values over all \(K\in\binom{\mathcal P}{k}\).
When \(\max n_i\ge3\), the first score simplifies to
\(\Gamma(K)=e_K\min\{n_1n_2,n_1n_3,n_2n_3\}\).
When \(\max(n_i,n_j)\ge2\), the zero-width score simplifies to
\(\Gamma_2(K)=|Z_\nu|\min(n_i,n_j)\).
Their interpretation as feasible packing masses is proved in
Section~\ref{sec:packings-on-a-k-element-set}.

Fix a clique matching \(b_i\in C_i\) and its basis
\(S=\{b_1,\ldots,b_r\}\). Put an arc \(i\to j\) on row indices
when \(b_j\in C_i\). Reachability allows paths of length zero.
A row-index set is forward closed if every row reachable from it
belongs to it. Its representative set is
\(R_J=\{b_i:i\in J\}\). A strongly connected component consists of
mutually reachable indices; it is a sink component if no arc leaves
it inside the directed graph under consideration. For \(x\notin S\),
\[
D_x=\{b_i:S-b_i+x\text{ is a clique basis}\},\qquad d_x=|D_x|.
\]
{\revcolor The colour is \emph{active} when \(D_x\ne\varnothing\), equivalently when it
occurs in a clique row. For a forward-closed set \(J\) put
\(I_J(x)=\{i\in J:x\in C_i\}\), the rows of \(J\) directly containing
\(x\) (reachability need not be direct), and call \(x\)
\emph{\(J\)-active} if \(I_J(x)\ne\varnothing\). Every \(J\)-active colour
is active, but a colour may be active solely through rows outside
\(J\); for such a colour nothing is asserted about the rows of \(J\)
(see Remark~\ref{rem:local}). When \(J\) is clear we write \(I(x)\) for
\(I_J(x)\).}
The following dictionary records the scalar and set parameters of
the dense proof; none changes the global graph parameters.

\begingroup\small
\begin{longtable}{@{}p{.23\linewidth}p{.71\linewidth}@{}}
\toprule Symbol & Definition and scope \\\midrule\endhead
\bottomrule\endfoot
\(s,s_2,s_3\) & \(|S\cap A_1|,|S\cap A_2|,|S\cap A_3|\), with \(s_2\le s_3\) after relabelling. \\
\(W,u,\delta\) & \(W=A_1\setminus S\), \(u=|W|=p-s\), \(\delta=u-2\). \\
\(J_1,R_1,\ell,c\) & Forward closure of rows represented in \(A_1\); \(R_1=R_{J_1}\), \(\ell=|J_1|\), \(c=r-\ell\), when \(s>0\). \\
\(d\) & Omission budget \(\delta-c\) for a row inside \(R_1\cup W\); in the saturation paragraph, the stated common omission budget of its closed set. \\
\(J_3,R_3\) & Forward closure of rows represented in \(A_3\), and \(R_3=R_{J_3}\), when \(s_3\ge s_2+2\). \\
\(\eta,\epsilon,w_2,V\) & \(\eta=s_3\), \(\epsilon=r-\eta\), \(w_2=k-s_2\), \(V=A_3\setminus S\), \(|V|=\epsilon+2\). \\
\(a_x,a_y,z_{xy}\) & \(|D_x\setminus D_y|,|D_y\setminus D_x|,|D_x\cap D_y|\), for distinct active colours \(x,y\). \\
\(H_w,g,F_u(\ell)\) & \(\begin{aligned}[t]
H_w&=\min\{(u-2)(\epsilon+2),u\epsilon,w_2\epsilon\},\\
g&=\delta(p-\delta),\\
F_u(\ell)&=1+\frac{4\ell}{u}+\frac{\ell(\ell-1)}{u(u-1)}.
\end{aligned}\) \\
\(D,D_0\) & Maximum number of \(J_3\)-rows reaching one \(W\)-colour; \(D_0=\lceil\eta^2/(u+\eta)\rceil\) in the component argument. \\
\(L_{33},L_{11},L_{13}\) & \(\begin{aligned}[t]
L_{33}&=\epsilon\min(u,w_2),\\
L_{11}&=(\epsilon+2)\min(u-2,w_2),\\
L_{13}&=(\epsilon+1)\min(u-1,w_2).
\end{aligned}\)\newline
Two additions from \(V,V\), from \(W,W\), or from \(W,V\), respectively. \\
\(C_0\) & Balanced-case width \(k-s_3\). \\
\(Q_{\rm c},q\) & Coloops of the clique matroid restricted to \(A_3\), and their number; used when \(\epsilon=0\). \\
\(p_0,x,y,X,Y\) & Local nonnegative integer variables for the polynomial certificate: \(p_0=\max(6,2s+3)\), \(x=p-p_0\), \(y=k-p-1\); \(X,Y\) are translated variables. \\
\end{longtable}
\endgroup
The symbols \(u,v\) in compression denote colours, whereas \(u\)
after the normalized-matching paragraph denotes the integer width above; the scopes
are disjoint. Likewise the anchor \(d\) and the dense omission budget
\(d\) are always explicitly local. Auxiliary letters in a single
calculation are defined at that calculation.

\subsection{Packings on a \(k\)-element set}\label{sec:packings-on-a-k-element-set}

For any \(k\)-set \(K\) in the palette, let \(G_K\) have vertex set
\(K\), with edge \(uv\) when \(K\setminus\{u,v\}\) is a clique basis.
Put \(e_K=|E(G_K)|\) and \(n_i=|A_i\setminus K|\).

If all \(n_i>0\), form all ranges \[
(K\setminus\{u,v\})\cup\{a_1,a_2,a_3\},
\quad uv\in E(G_K),\quad a_i\in A_i\setminus K.
\] The colours outside \(K\) identify the three terminal choices, because the blocks are disjoint; the two omitted colours of \(K\) then identify the edge. Their representation is unique and their number is \(e_Kn_1n_2n_3\). A
contained \(k\)-blocker must have either two or three colours outside
\(K\). In the first case its \(k-2\) colours in \(K\) determine the omitted edge; its two outside colours determine two terminal choices and leave at most one width \(n_i\) choices. In the second, the blocker contains \(k-3\) colours of \(K\); the deleted edge must lie in the three unused vertices, leaving at most the number of edges on that three-vertex subset of \(G_K\). Thus unit weight divided by
\[
D=\max\{n_1,n_2,n_3,\ \max_{|T|=3}|E(G_K[T])|\}
\] is feasible. Indeed, give every displayed distinct range weight
\(1/D\), and zero weight elsewhere; the preceding two cases show that
each blocker receives load at most one. Its mass is
\(e_Kn_1n_2n_3/D\). If \(\max n_i\ge3\), every three-vertex graph
has at most three edges, so \(D=\max n_i\), and its mass is \begin{equation}\label{eq:positive-width-mass}
\Gamma(K)=e_K\min\{n_1n_2,n_1n_3,n_2n_3\}.
\end{equation} For \(p\ge3\), the sum of the widths is at least \(p+k\ge7\), so this
condition holds.

If exactly one width, say \(n_\nu\), is zero, let \[
Z_\nu=\{z\in K:\exists u\in A_\nu\cap(K\setminus\{z\}),\ uz\in E(G_K)\}.
\] For \(z\in Z_\nu\), use \(u\) on independent vertex \(\nu\); the other
two independent vertices receive colours outside \(K\). This gives
\(|Z_\nu|n_in_j\) distinct ranges \(K-z+a_i+a_j\). A blocker has one or
two colours outside \(K\), giving maximum multiplicity at most
\(\max(n_i,n_j,2)\). For one outside colour, the blocker has \(k-1\)
colours of \(K\), which identify \(z\), and only the other terminal
choice remains. For two outside colours, they identify both terminal
choices and the blocker has \(k-2\) colours of \(K\), leaving at most
two possible omissions \(z\). The range itself identifies \(z\) and
both outside colours, so no range is counted repeatedly. If \(\max(n_i,n_j)\ge2\), the mass is \begin{equation}\label{eq:zero-width-mass}
\Gamma_2(K)=|Z_\nu|\min(n_i,n_j).
\end{equation} Two blocks cannot both be contained in \(K\), since \(p+k>k\). Let
\(\mathrm{SPC}\) denote the maximum of these explicitly feasible masses
(using the unsimplified denominators when necessary). It suffices to
prove \(\mathrm{SPC}\ge pk\). Explicitly, for every applicable
\(K\) include the mass
\(e_Kn_1n_2n_3/\max\{n_1,n_2,n_3,\max_{|T'|=3}|E(G_K[T'])|\}\)
when all widths are positive, or
\(|Z_\nu|n_in_j/\max(n_i,n_j,2)\) when just \(n_\nu=0\).
The maximum over this finite list of feasible packings exists. We
choose one packing of sufficient mass; we do not add packings from
different cores without checking their common blocker capacities.

\subsection{A normalized matching and closed row sets}\label{sec:a-normalized-matching-and-closed-row-sets}

Choose a clique basis \(S=\{b_1,\ldots,b_r\}\), with \(b_i\in C_i\),
lexicographically minimizing \begin{equation}\label{eq:normalized-basis}
\left(|S\cap(A_1\cup A_2\cup A_3)|,\ 
s:=|S\cap A_1|,\ 
\max(s_2,s_3)\right),\qquad s_j=|S\cap A_j|.
\end{equation} Relabel the large blocks so \(s_2\le s_3\). Draw an arc \(i\to j\)
when \(b_j\in C_i\). For \(x\notin S\), let \[
D_x=\{b_i:S-b_i+x\text{ is a basis}\}.
\] \(b_i\in D_x\) exactly when row \(i\) can reach a row
containing \(x\). A directed path gives the replacement matching by
moving representatives along the path; conversely, the alternating path
in the symmetric difference of the two matchings gives this
reachability. More explicitly, for a simple path
\(i=i_0\to i_1\to\cdots\to i_q\) with \(x\in C_{i_q}\),
give row \(i_j\) the old representative \(b_{i_{j+1}}\) for
\(j<q\), give the last row \(x\), and keep all other representatives.
The new representatives are distinct and their set is \(S-b_i+x\).
Conversely, overlay a matching for that set with the original matching.
The alternating component starting at the lost colour \(b_i\) ends
at \(x\), since every row is matched in both matchings; reading its
rows gives the required directed path. This proves the assertion for
arbitrary rows, including external colours.

Let \(W=A_1\setminus S\), \(u=|W|=p-s\), and \(\delta=u-2\). If \(s>0\),
take the forward closure \(J_1\) of rows represented in \(A_1\), and put
\(R_1=\{b_i:i\in J_1\}\), \(\ell=|J_1|\), \(c=r-\ell\). Every row of \(J_1\)
is contained in \(R_1\cup W\): reaching an unused colour outside the
three blocks would improve the first coordinate of \eqref{eq:normalized-basis}, and reaching an
unused colour of \(A_2\) or \(A_3\) would improve the second. Forward
closure accounts for all selected colours. Since these rows have size
\(k\), \begin{equation}\label{eq:small-closure-budget}
\ell+u\ge k,\quad 0\le c\le\delta,\quad s\le p-2.
\end{equation} Each such row omits exactly \(d=\delta-c\) colours of \(R_1\cup W\).

Put \begin{equation}\label{eq:large-closure-parameters}
\eta=s_3,\quad \epsilon=r-\eta,\quad w_2=k-s_2,\quad V=A_3\setminus S,\quad |V|=\epsilon+2.
\end{equation}
If \(s_3\ge s_2+2\), similarly take the forward closure \(J_3\) of the
rows represented in \(A_3\), and define \(R_3=\{b_i:i\in J_3\}\).
Every row of \(J_3\) lies in \(R_3\cup W\cup V\). Reaching an unused
\(A_2\)-colour decreases the third coordinate of \eqref{eq:normalized-basis}, reaching an
external colour decreases the first, and reaching \(W\) is allowed.
These are the only possibilities.

\subsection{Exchange and saturation estimates}\label{sec:exchange-and-saturation-estimates}

Call an unused colour active if it occurs in a clique row, equivalently if \(D_x\ne\varnothing\). For distinct active \(x,y\notin S\), put \(d_x=|D_x|\), \(d_y=|D_y|\).
Then \begin{equation}\label{eq:exchange-edge-bounds}
|E(G_{S+x+y})|\ge1+2\max(d_x,d_y),\qquad
|E(G_{S+x+y})|\ge2|D_x\cup D_y|.
\end{equation} Indeed the complements of clique bases on \(S+x+y\) are the bases of
a rank-two matroid. Its nonloops form parallel classes; two elements make an edge exactly when
they are in different classes. Here is the rank-two argument.
For nonloops, declare two distinct elements related when they do not
form a basis. Let \(\xi_1,\xi_2,\xi_3\) be nonloops with
\(\{\xi_1,\xi_2\}\) and \(\{\xi_2,\xi_3\}\) nonbases. If
\(\{\xi_1,\xi_3\}\) were a basis, choose a basis
\(\{\xi_2,\xi_4\}\) containing \(\xi_2\). Exchange from this basis
to \(\{\xi_1,\xi_3\}\), removing \(\xi_4\), would make one of
the two nonbases a basis. Thus the relation, completed by equality,
is transitive, and its classes have the asserted description. This elementary
rank-two description follows from the basis exchange axiom; the latter
for transversal bases follows from alternating matching paths. Since
\(xy\) is an edge, \(x,y\) are in distinct classes. Write
\(a_x=|D_x\setminus D_y|\), \(a_y=|D_y\setminus D_x|\),
\(z_{xy}=|D_x\cap D_y|\). There are \(1+d_x+d_y\) edges incident with \(x\)
or \(y\), and at least \(a_xa_y+(a_x+a_y)z_{xy}=d_xd_y-z_{xy}^2\) on
\(S\). If \(d_x\ge d_y\), this last expression is at least
\(d_y(d_x-d_y)\ge d_x-d_y\), proving the first inequality. Subtracting
\(2(a_x+a_y+z_{xy})\) from the full lower bound gives
\((a_x-1)(a_y-1)\ge0\) when \(z_{xy}=0\), and
\(1+a_xa_y+(z_{xy}-1)(a_x+a_y)\ge0\) when \(z_{xy}\ge1\). This proves the second. In the case \(z_{xy}=0\), activity gives
\(a_x=d_x\ge1\) and \(a_y=d_y\ge1\), which justifies the product
sign. In the other case all terms in
\(1+a_xa_y+(z_{xy}-1)(a_x+a_y)\) are nonnegative.
For the first inequality, activity also gives \(d_y\ge1\) after
interchanging \(x,y\) if necessary. If \(y\) is a loop of the clique matroid, then \begin{equation}\label{eq:loop-edge-count}
|E(G_{S+x+y})|=1+d_x.
\end{equation}

We shall also use the following saturation argument. Suppose a
forward-closed row set \(J\) has all its rows in \(R_J\cup W\), each
missing \(d\) colours there. Let \(I(x)\) be the rows of \(J\) directly
containing \(x\in W\). If \(|I(x)|\ge d\), every row of \(J\) reaches
\(x\): a row that cannot do so omits both \(x\) and the representatives
of \(I(x)\), more than \(d\) colours. Here a row unable to reach \(x\) cannot contain the
representative of any row that directly contains \(x\), since the
resulting arc would give such a path. The omitted representatives are
distinct and belong to \(R_J\), whereas \(x\notin R_J\).
Likewise, if
\(|I(x)\cup I(y)|\ge d-1\), every row reaches \(x\) or \(y\): a counterexample would omit
the two distinct colours and at least \(d-1\) distinct representatives,
a total of at least \(d+1\) omissions. {\revcolor In
particular, for \(d=1\) we obtain the \emph{local} implication
\begin{equation}\label{eq:local-reachability}
I_J(x)\ne\varnothing\ \Longrightarrow\ R_J\subseteq D_x
\qquad(x\in W),
\end{equation}
that is, every row of \(J\) reaches each \(J\)-active colour of \(W\).
For \(d=2\), if \(x,y\in W\) both occur in one row of \(J\), then
\(|I(x)\cup I(y)|\ge1=d-1\), so \(D_x\cup D_y\supseteq R_J\). Neither
statement concerns colours of \(W\) that are active only outside \(J\).

\begin{remark}\label{rem:local}
The restriction to \(J\)-active colours cannot be dropped. Let
\(p=4\), \(k=6\), \(A_1=\{x,y,z,w\}\), \(A_3=\{1,\dots,6\}\), \(A_2\) any
six-set disjoint from both, and
\(C_1=C_2=C_3=\{1,2,3,y,z,w\}\), \(C_4=\{4,5,6,x,y,z\}\). All colours of
every row lie in \(A_1\cup A_3\), and \(S=\{1,2,3,4\}\) minimises
\eqref{eq:normalized-basis} (it has \(s=0\), \(s_2=0\), \(s_3=4\)), so
\(W=A_1\). Rows \(1,2,3\) form a forward-closed set \(J\) with
\(R_J=\{1,2,3\}\). The colour \(x\) is active, but
\(I_J(x)=\varnothing\) and indeed \(D_x=\{4\}\): no row of \(J\) reaches
it. By contrast \(D_y=D_z=S\) and \(D_w=\{1,2,3\}\), in accordance with
\eqref{eq:local-reachability}.
\end{remark}
}
Any two different clique rows possess distinct alternatives
\(x,y\notin S\), since each row has at least two such alternatives.
Direct replacement yields four deletion edges on \(S+x+y\). To identify them,
take distinct rows \(i,j\) with alternatives \(x\in C_i\setminus S\),
\(y\in C_j\setminus S\), \(x\ne y\). Keep the old matching, replace
only row \(i\), replace only row \(j\), or replace both. Complements
of the resulting bases are respectively
\(\{x,y\},\{b_i,y\},\{b_j,x\},\{b_i,b_j\}\), four different edges. When
\(u>2,\epsilon\ge1\), every possible location of \(x,y\), including
external colours, gives width product at least \begin{equation}\label{eq:four-edge-width-factor}
H_w=\min\{(u-2)(\epsilon+2),\ u\epsilon,\ w_2\epsilon\}.
\end{equation} To see this, start with widths \((u,w_2,\epsilon+2)\), where
\(w_2\ge\epsilon+2\), and remove at most two units. For each product of
two widths, its minimum is obtained by putting both removals on one
factor: the product is concave as the removals are split. Taking all
pairs gives \eqref{eq:four-edge-width-factor}. Thus \(4H_w\ge pk\) is sufficient.

\subsection{The small-closure case, \(p\ge6\)}\label{sec:the-small-closure-case-pge6}

Assume \(\delta\le\lfloor(p-2)/2\rfloor\). Then \(s>0\), so \eqref{eq:small-closure-budget} applies.
If \(\delta=0\), then \(c=0\), all rows equal \(S\cup W\), and this
\(k\)-set contains \(A_1\). Its deletion graph is complete, \(Z_1=K\),
and the other widths are at least \(p\); \eqref{eq:zero-width-mass} proves the result.

For \(\delta>0\), use \(K=S+x+y\) with \(x,y\in W\). Its minimum width
product is at least \begin{equation}\label{eq:small-closure-width-factor}
g=\delta(p-\delta).
\end{equation} Indeed \(s_2+s_3\le k-2-s=k-p+\delta\), so both other widths are at
least \(p-\delta\). Their product \((k-s_2)(k-s_3)\) is smallest when the
sum \(s_2+s_3\) is split as unevenly as possible, so it is at least
\(k(p-\delta)\). Together with the first width \(\delta\), every product of two widths is at
least \(g\), because \(\delta\le p-\delta\).

{\revcolor In the cases \(\delta=1,2\) choose \(x\ne y\) in \(W\) occurring in
one common row of \(J_1\). Such a row lies in \(R_1\cup W\), contains at
most \(\ell\) colours of \(R_1\) and has size \(k=\ell+2+c\), so it
contains at least \(c+2\ge2\) colours of \(W\); thus
\(I(x),I(y)\ne\varnothing\).
For \(\delta=1\): if \(d=1\), \eqref{eq:local-reachability} gives
\(D_x,D_y\supseteq R_1\); if \(d=0\), all rows equal \(R_1\cup W\) and
contain \(x,y\) directly. Either way \(x,y\) have degree at least
\(\ell\ge k-3\). Thus the
mass is at least \((2k-5)(p-1)\ge pk\).} The difference is increasing
with \(k\), and at \(k=p+1\) is \(p^2-6p+3>0\). {\revcolor For \(\delta=2\), the chosen
\(x,y\) satisfy \(D_x\cup D_y\supseteq R_1\): for \(d=2\) by the
two-colour saturation statement, for \(d=1\) by
\eqref{eq:local-reachability}, for \(d=0\) because the rows contain
\(x,y\) directly. Hence \eqref{eq:exchange-edge-bounds}}
gives mass at least \(4(k-4)(p-2)\ge pk\). At \(k=p+1\) the difference
is \(3p^2-21p+24>0\).

For \(\delta\ge3\), average the deletion-edge count over \(\binom W2\).
Every row of \(J_1\) has at least two \(W\)-alternatives. Counting
one-representative deletions contributes at least \(2\ell(u-1)\) to the
sum, and each pair of rows contributes at least one two-representative
deletion, by choosing distinct alternatives. The base edge contributes
once for every core. For clarity, if row \(i\) has \(a_i\ge2\)
alternatives in \(W\), a fixed alternative produces a deletion edge
with every other member of \(W\). Thus the one-representative edges
contribute \(a_i(u-1)\ge2(u-1)\) for that row across all cores.
For two different rows, choose distinct alternatives; replacing both
rows produces the deletion of their two representatives in at least
one core. Different row pairs give different such edges. Dividing the
total lower bound
\(\binom u2+2\ell(u-1)+\binom\ell2\) by \(\binom u2\), some core
has at least \begin{equation}\label{eq:average-edge-bound}
F_u(\ell)=1+\frac{4\ell}{u}+\frac{\ell(\ell-1)}{u(u-1)}
\end{equation} edges. Since \(\ell\ge \ell_0=k-2-\delta\), the remaining arithmetic inequality for this case is \(gF_u(\ell_0)\ge pk\). The derivative of \(F_u(\ell)/(\ell+u)\) has positive
numerator \(\ell^2+2u\ell+3u^2-4u\); therefore \(F_u(\ell_0)/k\), with \(k=\ell_0+u\), is increasing
in \(k\) for fixed \(p,\delta\). The factor \(g\) does not depend on
\(k\), so the worst permitted \(k\) is
\(p+1\). Write \(p=2\delta+2+b\), \(b\ge0\). After multiplication by the
positive denominator \(u(u-1)\), the difference at that endpoint is \[
\begin{split}
&2(\delta-3)(\delta+1)^2(\delta+2)\\
&+b(8\delta^3+12\delta^2-7\delta-10)
+b^2(6\delta^2+4\delta-2)+b^3\delta,
\end{split}
\] which is nonnegative for \(\delta\ge3\). The constant term is
nonnegative, and each coefficient of a positive power of \(b\) is
positive there: for example
\(8\delta^3+12\delta^2-7\delta-10\ge
8\delta^3+5\delta^2-10>0\), since \(7\delta\le7\delta^2\).
Multiplication by \(u(u-1)>0\) preserved the sign. This proves this case.

\subsection{Balanced large blocks, \(p\ge6\)}\label{sec:balanced-large-blocks-pge6}

Now \(\delta>\lfloor(p-2)/2\rfloor\), so \begin{equation}\label{eq:large-small-block-width}
0\le s\le\lfloor(p-3)/2\rfloor,\quad
\delta\ge\lfloor p/2\rfloor,\quad u\ge(p+3)/2.
\end{equation} First suppose \(s_3-s_2\le1\). Set \(C_0=k-s_3\); then
\(C_0\ge\lfloor(k+2+s)/2\rfloor\ge(k+s+1)/2\). The three terms of \(4H_w\)
are \(4\delta C_0\), \(4u(C_0-2)\), and \(4w_2(C_0-2)\). For the first, if \(2\delta\ge p\), then \(4\delta C_0\ge2\delta(k+s+1)\ge pk\). Otherwise \(p\) is odd and \(s=(p-3)/2\);
its difference from \(pk\) is at least \((p^2-6p+3)/2>0\). For the
second the difference is at least \[
(p-2s)k+2(p-s)(s-3).
\] It is nonnegative for \(s\ge3\); for \(s=0,1,2\), respectively, use
\(p(k-6)\), \((p-2)k-4(p-1)\), and \((p-4)k-2(p-2)\), with \(k\ge p+1\).
For the third, the minimum is at \(s=0\) with the largest balanced
occupations: it is at least \(k^2-4\) for even \(k\), and \(k^2-9\) for
odd \(k\). To obtain these values, minimize the widths by using
all \(r\) representatives in the large blocks and take \(s=0\).
For \(k=2j\) the balanced occupations are \(j-1,j-1\), giving
\(4(j+1)(j-1)=k^2-4\). For \(k=2j+1\) they are \(j-1,j\), giving
\(4(j+2)(j-1)=k^2-9\). Smaller total occupations increase the
widths. Since \(p\le k-1\), these bounds are at least \(pk\)
apart from the following possible exception: \[
(p,k,s,s_2,s_3)=(6,7,0,2,3).
\] Here the starting widths are \((6,5,4)\). Every pair of distinct
alternatives except a pair from \(V\) has minimum product at least
\(11\), so four edges suffice. If no such pair exists, every unused
alternative in every row belongs to \(V\): any alternative outside \(V\)
could be paired with a distinct alternative of another row. All rows are
then contained in \(S\cup V\), of size \(9\), and miss two colours. Two
alternatives from one row have exchange union all of \(S\), giving at
least \(10\) edges. The widths \((6,5,2)\) give mass at least
\(100>42\).

\subsection{Terminal components in the unbalanced case}\label{sec:terminal-components-in-the-unbalanced-case}

Assume \(s_3\ge s_2+2\). Consider sink strongly connected components of
the digraph induced on the forward-closed set \(J_3\). If one such
component \(T\) has no row containing a colour of \(W\), its rows lie in
\(\{b_i:i\in T\}\cup V\). Thus \(|T|\ge k-|V|=\eta\), and each row has at
least two \(V\)-alternatives. Two active colours of \(V\) are reachable
from every row of \(T\), giving \begin{equation}\label{eq:terminal-component-edge-bound}
e_K\ge1+2\eta.
\end{equation}

{\revcolor Otherwise all sink components contain a \(J_3\)-active \(W\)-colour.} Let \(D\)
be the maximum number of rows in \(J_3\) reaching a single \(W\)-colour.
Each sink has size at most \(D\); each of its rows contains at least
\(\eta-D\) colours of \(W\), because at most \(D+|V|\) of its colours can
be elsewhere. Every row of \(J_3\) reaches a sink. If \(D\ge \eta\), the lower bound below already holds. Otherwise \(\eta-D>0\), and each row reaches at least \(\eta-D\) distinct \(W\)-colours in a sink. Since \(|J_3|\ge \eta\), double counting
reachable row--colour pairs gives \begin{equation}\label{eq:reachable-degree-bound}
uD\ge |J_3|(\eta-D),\qquad
D\ge D_0:=\left\lceil\frac{\eta^2}{u+\eta}\right\rceil.
\end{equation} The algebra is
\(uD\ge|J_3|(\eta-D)\ge\eta(\eta-D)\), so
\((u+\eta)D\ge\eta^2\); integrality gives the ceiling.
If \(D\ge\eta\) the same conclusion holds because
\(\eta^2/(u+\eta)<\eta\). {\revcolor If at least two \(W\)-colours are \(J_3\)-active, pair a colour of maximum
degree with another; \eqref{eq:exchange-edge-bounds} yields \(e_K\ge1+2D_0\). If exactly one, say
\(x\), is \(J_3\)-active, all of \(J_3\) reaches \(x\): every sink
contains a row with a \(W\)-colour, necessarily \(x\), and every row of
\(J_3\) reaches a sink (this does not use \eqref{eq:local-reachability}).} Some \(V\)-colour is
active in a sink, since otherwise a \(k\)-row would lie in at most
\(r+1=k-1\) colours. The mixed pair has \(e_K\ge1+2\eta\).

The width factors for these three outcomes are, respectively, \begin{equation}\label{eq:component-width-factors}
L_{33}=\epsilon\min(u,w_2),\quad
L_{11}=(\epsilon+2)\min(u-2,w_2),\quad
L_{13}=(\epsilon+1)\min(u-1,w_2).
\end{equation} The three width triples are respectively
\((u,w_2,\epsilon)\), \((u-2,w_2,\epsilon+2)\), and
\((u-1,w_2,\epsilon+1)\). Since \(w_2\ge\epsilon+4\) in this
unbalanced case, the minimum pair product in each triple is exactly
the stated expression. This derives all three factors from
\eqref{eq:positive-width-mass}, rather than adding their scores.

We first dispose of \(\epsilon=0\), which forces \(s=0\) and
\(S\subseteq A_3\). All rows lie in \(A_1\cup A_3\). In the matroid
restricted to \(A_3\), let \(Q_{\rm c}\subseteq S\) be the set of coloops,
\(q=|Q_{\rm c}|\). For \(K=A_3\), the nonisolated deletion vertices are exactly
\(k-q\); hence \eqref{eq:zero-width-mass} gives \(p(k-q)\), enough when \(q=0\). If \(q>0\),
the rows represented by \(Q_{\rm c}\) are exactly those unable to reach \(V\).
They are forward closed and contained in \(Q_{\rm c}\cup W\); hence
\(q\ge k-p\), and each has at least \(k-q\ge2\) \(W\)-alternatives.
Every sink contains a \(W\)-colour: a sink unable to reach \(V\) has all its rows in its selected representatives together with \(W\). Without a \(W\)-colour such a row would have at most \(r=k-2<k\) colours; a sink containing \(V\) is disjoint from \(Q_{\rm c}\), has size
at most \(r-q\le p-2\), and therefore needs a \(W\)-colour as well. The
same double count on all \(r\) rows gives \[
D\ge\left\lceil\frac{r^2}{p+r}\right\rceil
\ge\lceil r/2\rceil,
\] where \(p\le r+1\). In detail,
\(r^2/(p+r)\ge r^2/(2r+1)>(r-1)/2\); rounding up gives
\(D\ge\lceil r/2\rceil\). {\revcolor There are two \(J\)-active \(W\)-colours (those occurring in the rows of a sink). Their core}
has width factor \(2(p-2)\), and mass at least \(2(p-2)(k-1)\ge pk\) for
\(p\ge5\); at \(k=p+1\) the difference is \(p(p-5)\).

\subsection{Numerical completion for \(p\ge6\)}\label{sec:numerical-completion-for-pge6}

We retain \eqref{eq:large-small-block-width}, assume \(\epsilon\ge1\), and use \begin{equation}\label{eq:unbalanced-constraints}
s+s_2\le\epsilon,\quad w_2\ge \eta+s+2,\quad w_2\ge\epsilon+4.
\end{equation} If \(\epsilon\ge r/2\), then \(\eta\le r/2\), \(s_2\le \eta-2\), and
\(w_2\ge(k+6)/2\). The second and third terms of \(4H_w\) are at least
\((p+3)(k-2)\ge pk\) and \((k-2)(k+6)>pk\). For even \(k\) the first is
at least \((p-1)(k+2)\ge pk\), using \(k\le2p-2\); for odd \(k\) it is
at least \((p-1)(k+3)>pk\).

The complementary parameter region is \(1\le\epsilon<r/2\). Then \(2\eta\ge k-1\), so the edge
bound \eqref{eq:terminal-component-edge-bound} is at least \(k\). Suppose first \(s=0\), \(u=p\). In the
\(33\) outcome, \(\epsilon=1\) gives \(L_{33}=p\); for \(\epsilon\ge2\),
both \(u,w_2\) are at least \(p/2\), so \(L_{33}\ge p\). In the mixed
outcome, \(L_{13}\ge p\). For the \(11\) outcome, \(p\le2\eta\), so
\(D_0\ge \eta/3\). If \(\epsilon\ge4\), \(L_{11}\ge3p\) and
\(1+2D_0\ge(k+2)/3\). If \(1\le\epsilon\le3\), \(w_2\ge p-2\) and the mass
is at least \[
\frac{(p-2)(\epsilon+2)(2k-1-2\epsilon)}3.
\] The expression in \(\epsilon\) is concave; the endpoint \(3\) exceeds
endpoint \(1\) by a positive multiple of \(4k-26\), which is positive because \(k\ge p+1\ge7\). The latter gives
\((p-2)(2k-3)\ge pk\), whose difference at \(k=p+1\) is \(p^2-6p+2>0\).

Now \(s\ge1\). For the \(33\) outcome and \(\epsilon\ge2\), \eqref{eq:large-small-block-width},\eqref{eq:unbalanced-constraints}
give \(L_{33}\ge p+3\). If \(\epsilon=1\), then \(s=1,s_2=0\); the
difference from \(pk\) is at least \((p-2)k-5p+5\ge p^2-6p+3>0\). For
the mixed outcome, \(u-1\ge(p+1)/2\), \(w_2\ge(p+3)/2\), and
\(\epsilon+1\ge2\), so \(L_{13}\ge p+1\).

For the \(11\) outcome with \(\epsilon\ge5\), \(u\le p-1\le2\eta\), whence
\(D_0\ge \eta/3\), \[
L_{11}\ge7(p-1)/2,\quad
1+2D_0\ge(k+2)/3,\quad
\frac{7(p-1)(k+2)}6\ge pk.
\] The last inequality follows from \(p\ge7\), \(k\ge13\): its numerator
difference is \((p-7)k+14(p-1)\ge0\). Here \(p\ge7\) follows from
\(k<2p\) and \(\epsilon< (k-2)/2\); the upper restriction in \eqref{eq:dense-domain} is part
of this argument.

For \(1\le\epsilon\le4\), \(1\le s\le\epsilon\), and \(w_2>u-2\), the required arithmetic inequality is
\begin{equation}\label{eq:ceiling-score-inequality}
(1+2\lceil \eta^2/(u+\eta)\rceil)(u-2)(\epsilon+2)\ge pk.
\end{equation} The following explicit polynomial certificate completes the
arithmetic without a scan over \(p,k\). Put \(p_0=\max(6,2s+3)\),
\(x=p-p_0\), \(y=k-p-1\). Both are nonnegative and
\(x+y\ge2\epsilon+2-p_0\). The coefficients, in order
\(x^3,x^2y,xy^2,x^2,xy,y^2,x,y,1\), of \begin{equation}\label{eq:polynomial-certificate}
(u-2)(\epsilon+2)(u+\eta+2\eta^2)-pk(u+\eta)
\end{equation} are:

\begin{center}\small
\begin{tabular}{@{}ll@{}}\toprule
$(\epsilon,s,p_0)$ & Coefficients in the stated order\\\midrule
\(1,1,6\) & \(4,9,5,37,53,12,84,57,-9\) \\
\(2,1,6\) & \(6,13,7,46,67,18,84,66,-24\) \\
\(2,2,7\) & \(6,13,7,57,78,17,133,85,-12\) \\
\(3,1,6\) & \(8,17,9,47,73,24,50,51,-69\) \\
\(3,2,7\) & \(8,17,9,62,88,23,108,83,-58\) \\
\(3,3,9\) & \(8,17,9,101,137,31,356,231,230\) \\
\(4,1,6\) & \(10,21,11,40,71,30,-6,12,-108\) \\
\(4,2,7\) & \(10,21,11,59,90,29,53,57,-122\) \\
\(4,3,9\) & \(10,21,11,108,151,39,314,228,108\) \\
\(4,4,11\) & \(10,21,11,157,212,49,727,475,834\) \\
\bottomrule\end{tabular}\end{center}

In the sixth, ninth and tenth rows (that is, \((\epsilon,s,p_0)=(3,3,9),(4,3,9),(4,4,11)\)) all coefficients are nonnegative, so the polynomial is nonnegative for \(x,y\ge0\). For the
first five, substituting \(x=X+1\) or \(y=Y+1\) gives nonnegative
coefficients; the origin in the fourth and fifth rows is inadmissible.
For the seventh and eighth, substituting \(x=X+2\) or \(y=Y+2\) does so;
their domains \(x+y\ge4\) and \(x+y\ge3\) ensure one of these
substitutions applies. This leaves the origins of the first three rows.
They correspond to \((p,k,s,\epsilon)=(6,7,1,1),(6,7,1,2),(7,8,2,2)\).
In all three \(D_0=2\); \eqref{eq:ceiling-score-inequality} has left side \(45,60,60\), respectively,
and right side \(42,42,56\). This completes all cases \(p\ge6\).

\subsection{The cases \(p\le5\)}\label{sec:the-cases-ple5}

There is no integer \(k\) for \(p=1\). For \(p=2\), necessarily
\(k=3,r=1\). If the row contains an external colour \(b\), use
\(K=A_1+b\): at least two vertices are in \(Z_1\), and both other widths
are \(3\), giving mass \(6\). {\revcolor If the row lies in the block union and
meets \(A_1\), it also contains a colour \(b\) in a large block, say
\(b\in A_3\) (the case \(b\in A_2\) is symmetric). Write
\(A_1=\{a,a'\}\) with \(a\in C_1\), and \(K=A_1\cup\{b\}\). The clique
basis is a single colour of \(C_1\cap K\supseteq\{a,b\}\), so
\(K\setminus\{a',b\}=\{a\}\) and \(K\setminus\{a,a'\}=\{b\}\) are bases:
\(a'b\) and \(aa'\) are edges of \(G_K\) (if also \(a'\in C_1\), \(G_K\)
is complete). The claim that two colours of \(K\) are active need not
hold: for \(C_1=\{a,b,c\}\) with \(b,c\in A_3\) and \(S=\{b\}\), only \(a\)
is active in \(K\), and we do not use it. Instead, directly from the two
edges: \(a'\in Z_1\) via \(a\in A_1\cap(K\setminus\{a'\})\) and \(aa'\);
\(b\in Z_1\) via \(a'b\); \(a\in Z_1\) via
\(a'\in A_1\cap(K\setminus\{a\})\) and \(aa'\). Hence \(Z_1=K\), so
\(|Z_1|=3\). Since \(n_2=3\), \(n_3=2\), \eqref{eq:zero-width-mass}
applies (\(\max(n_2,n_3)\ge2\)) and gives
\(|Z_1|\min(n_2,n_3)=3\cdot2=6=pk\).} If the row avoids \(A_1\) (it then has no external colour, by the first case, so it lies in \(A_2\cup A_3\)),
two of its three colours lie in one large block \(A_\ell\), by the pigeonhole principle. Take \(K=A_\ell\).
All three deletion vertices are nonisolated, so \eqref{eq:zero-width-mass} gives \(3\cdot2=6\).

Let \(3\le p\le5\), first with \(s>0\). Use \(J_1\). If \(\delta=0\),
the argument for \(\delta=0\) in Section~\ref{sec:the-small-closure-case-pge6} applies; it does not use \(p\ge6\). For \(d=\delta-c=0\), all rows of \(J_1\) equal
\(R_1\cup W\), and the core \(S+x+y\) has at least \(\binom{\ell+2}{2}\)
edges. For \(d=1\) use \(1+2\ell\); for \(d=2\) use \(2\ell\). {\revcolor These
statements follow respectively by freely rematching the identical rows,
\eqref{eq:local-reachability}, and the two-colour saturation estimate,
where \(x,y\) are two colours of \(W\) occurring in a common row of
\(J_1\) (there are at least \(c+2\ge2\) of them, as in
Section~\ref{sec:the-small-closure-case-pge6}), so that
\(I(x),I(y)\ne\varnothing\).} For \(p=3\) only
\(s=1,\delta=0\) occurs. For \(p=4,s=1,\delta=1\), the width factor is
at least \(3\); \(k=6,7\) give masses at least \(27,33\). For
\(p=5,s=2,\delta=1\), the factor is at least \(4\); already \(k=6\)
gives masses \(36,40\) for \(c=0,1\), increasing thereafter. For
\(p=5,s=1,\delta=2\), the factor is at least \(6\); at \(k=6\),
\(c=0,1,2\) give \(48,42,36\), increasing faster than \(5k\). The
remaining positive-\(s\) case is \(p=4,k=5,s=1,\delta=1\). If \(c=0\)
the mass is \(21\). If \(c=1\), then \(\ell=2\) and \(d=0\), so the two rows of \(J_1\) both equal
\(R_1\cup W\) (five colours). When \(s_3\le1\), the other
widths are at least \(4\), giving mass \(24\). Otherwise
\(s_3=2,s_2=0\). The two closed rows contain the one selected small
colour and a selected large colour, and are identical. The third row
either reaches them or directly contains \(W\), since avoiding both
leaves at most the third representative and \(V\), four colours. {\revcolor Thus
some \(x\in W\) has \(d_x=3\), while every other \(y\in W\) has
\(d_y\ge2\) (every colour of \(W\) occurs in the two identical closed
rows, which contain all of \(W\), so \eqref{eq:local-reachability}
applies to each).} If \(d_y=2\), the rank-two count preceding \eqref{eq:exchange-edge-bounds} gives at
least eight edges. If \(d_y=3\), its seven incident edges are
supplemented by the edge deleting both closed-row representatives,
obtained by their direct \(W\)-alternatives. Widths \((1,5,3)\) give
mass at least \(24\).

Next let \(s=0,\epsilon>0\). Direct substitution in \eqref{eq:four-edge-width-factor}, using
\(p<k<2p,\ 0\le s_2\le\min(\eta,\epsilon)\), leaves only the following
cases where \(4H_w<pk\). This is a finite list of explicitly bounded
integers, not a computer certificate. {\revcolor The entries in the three score
columns are lower bounds from
\eqref{eq:terminal-component-edge-bound}--\eqref{eq:component-width-factors}.
These are valid only when \(s_3\ge s_2+2\) (Section~\ref{sec:terminal-components-in-the-unbalanced-case})
and \(w_2\ge\epsilon+4\). For the first two rows (\(k=5\), \(\epsilon=1\),
so \(r=3\) and \(s_3=\eta=k-2-\epsilon=2\)) this holds only for
\(s_2=0\), and even then the \(11\) column lies below \(pk\)
(\(9<15\) and \(18<20\)). For \(s_2=1\) the subcase is balanced
(\(s_3=s_2+1\), \(w_2=4<\epsilon+4\)) and the component estimates do not
apply at all. These two rows are therefore not settled by the table for
either value of \(s_2\); they are treated by the separate argument below,
which works directly with the width triples \((u,w_2,\epsilon+2)\) and
\(w_2\in\{4,5\}\) and uses none of the component estimates. Their score
cells are marked ``see below''.}

\begin{center}\small
\begin{tabular}{@{}llrrrrr@{}}\toprule
$(p,k,\epsilon)$ & $s_2$ & $D_0\ge$ & $33$ & $11$ & Mixed & $pk$\\\midrule
\(3,5,1\) & \(0,1\) & \multicolumn{4}{c}{\revcolor see below} & 15 \\
\(4,5,1\) & \(0,1\) & \multicolumn{4}{c}{\revcolor see below} & 20 \\
\(4,6,1\) & \(0,1\) & 2 & 28 & 30 & 42 & 24 \\
\(4,7,1\) & \(0,1\) & 2 & 36 & 30 & 54 & 28 \\
\(5,6,1\) & \(0,1\) & 2 & 35 & 45 & 56 & 30 \\
\(5,7,1\) & \(0,1\) & 2 & 45 & 45 & 72 & 35 \\
\(5,8,1\) & \(0,1\) & 3 & 55 & 63 & 88 & 40 \\
\(5,9,1\) & \(0,1\) & 4 & 65 & 81 & 104 & 45 \\
\(5,9,2\) & \(0,1,2\) & 3 & 110 & 84 & 132 & 45 \\
\bottomrule\end{tabular}\end{center}

{\revcolor The last seven rows have \(s_3-s_2\ge2\) for every admissible \(s_2\), so
the component argument applies and each possible outcome meets \(pk\).
The first two rows, \(k=5\), \(\epsilon=1\), are treated as follows
(for both \(s_2=0\) and \(s_2=1\)). For \(p=3,k=5,\epsilon=1\), every}
alternative pair except \(WW,VV\) has four-edge mass at least \(16\)
(the width triples after removing the pair are \((1,w_2,3)\) for \(WW\),
\((3,w_2,1)\) for \(VV\), \((2,w_2,2)\) for \(WV\), and at least as large
products for every other pair, where \(w_2\in\{4,5\}\)). If
no such pair exists, all unused alternatives lie entirely in \(W\) or
entirely in \(V\). Indeed an alternative outside those two sets pairs
safely with a distinct alternative in another row, and the presence of
both a \(W\)- and a \(V\)-alternative forces a mixed pair between
different rows, since each row has at least two alternatives. All rows
then lie in \(S\cup W\) or \(S\cup V\), a six-set; missing budget one
gives two full-degree colours, at least seven edges and mass \(21\). For
\(p=4,k=5,\epsilon=1\), only \(VV\) is unsafe; its exclusivity forces
all alternatives into \(V\). The same budget-one argument gives seven
edges and mass \(28\).

Finally \(\epsilon=0\). The coloop argument of Section~\ref{sec:terminal-components-in-the-unbalanced-case} applies; \(q=0\) is
already settled and \(p=5\) needs no change. For \(p=4,k=5\) or \(7\),
\eqref{eq:reachable-degree-bound} gives \(D\ge2\) or \(3\), respectively, and the \(WW\) mass is
\(20\) or \(28\). For \(p=3,k=4\), \(r=2,q\ge1\). If \(q=1\), its row is
\(Q_{\rm c}\cup W\), and the other row reaches \(Q_{\rm c}\) or contains \(W\), since
avoiding both leaves only three colours. If \(q=2\), all rows lie in the
five-set \(S\cup W\) with missing budget one. {\revcolor In either case choose \(x\in W\) occurring in a row of the closed set to
which \eqref{eq:local-reachability} is applied (the row of \(Q_{\rm c}\)
when \(q=1\); all rows when the budget is one). Then every row reaches
\(x\), so \(x\) has full degree \(r\).} For \(p=3,k=5\), \(r=3,q\ge2\); if
\(q=2\), the two closed rows are \(Q_{\rm c}\cup W\), and the other reaches them
or contains \(W\); if \(q=3\), use missing budget one again. Once more
\(d_x=r\). Choose \(y\in A_2\), a loop since all rows lie in
\(A_1\cup A_3\). Equation \eqref{eq:loop-edge-count} gives \(1+r\) edges, widths
\((p-1,k-1,2)\), and masses \(12,16\).

For \(p=4,k=6\), \(r=4,q\ge2\), we show \(D\ge3\). If \(q=2\), both
\(Q_{\rm c}\)-rows contain all four \(W\)-colours. Any other row reaching \(Q_{\rm c}\)
suffices; otherwise an outside sink has size at most two and needs at
least two \(W\)-colours, one of which is also reached by the two
\(Q_{\rm c}\)-rows. {\revcolor If \(q=3\), the three rows represented by \(Q_{\rm c}\) form a
forward-closed set \(J\) with \(R_J=Q_{\rm c}\), contained in the
seven-set \(Q_{\rm c}\cup W\); each omits exactly one colour there
(\(d=1\)). Since a row has size \(6\) and \(|Q_{\rm c}|=3\), it contains at
least three colours of \(W\). Pick \(x\in W\) in one of these rows; then
\(I_J(x)\ne\varnothing\), and \eqref{eq:local-reachability} gives
\(Q_{\rm c}\subseteq D_x\), hence \(D\ge3\). (A colour of \(W\) occurring
only in the fourth row is active but is not used; see
Remark~\ref{rem:local}.)} If
\(q=4\), there are no \(V\)-alternatives; assuming \(D\le2\), every sink
has size at most two, but a six-element row then forces size two and all
of \(W\). {\revcolor Every row reaches a sink, hence a row containing each
\(W\)-colour, so each \(W\)-colour has degree four, a contradiction.
Pair a colour \(x\in W\) of degree at least three with a
loop \(y\in A_2\). By \eqref{eq:loop-edge-count} there are at least
\(1+d_x\ge4\) edges; the widths are \((3,5,2)\), so
\eqref{eq:positive-width-mass} gives mass at least
\(4\cdot3\cdot2=24=pk\).} This exhausts \eqref{eq:dense-domain}. To make the partition explicit:
\(p=1\) has empty domain, \(p=2\) is direct, and \(p=3,4,5\) have
been split into \(s>0\), \(s=0,\epsilon>0\), and \(\epsilon=0\).
For \(p\ge6\), the small-closure case covers
\(\delta\le\lfloor(p-2)/2\rfloor\); its complement is split into
balanced occupations and \(s_3\ge s_2+2\), with the latter divided
into \(\epsilon=0\), \(\epsilon\ge r/2\), and
\(1\le\epsilon<r/2\). The last region separates \(s=0\) from
\(s\ge1\), and the remaining bounded \(\epsilon\) values are exactly
the ten polynomial rows. Every packing used has already had its
blocker capacity checked. This proves Theorem~\ref{thm:dense}.

\section{Lists with Overlapping Independent Blocks}\label{sec:overlap-cases}
Let \(X_1,X_2,X_3\) be the lists of the three independent vertices. We
classify according to which of the pairwise intersections
\(X_1\cap X_2\), \(X_2\cap X_3\), \(X_1\cap X_3\) are nonempty; a common
colour in all three is handled in Section~\ref{sec:global-fractional-bound}.
\subsection{Zero and one pair intersection}\label{sec:zero-and-one-pair-intersection}

Suppose \(X_1,X_2,X_3\) are disjoint and \(k\ge3\). Choose
\(A_1\subseteq X_1\) of size \(p=\lfloor k/2\rfloor+1\), and take
\(A_2=X_2,A_3=X_3\). Then \(1\le p<k<2p\). Theorem~\ref{thm:dense} and extension by
zero give \begin{equation}\label{eq:disjoint-list-bound}
\tau^*(L)\ge pk\ge f(k).
\end{equation} Any deleted colour of \(X_1\) still present in a clique row is simply
an external colour in Theorem~\ref{thm:dense}. No restriction is imposed on that
row.

Now suppose exactly one pair intersects, say \(D=X_1\cap X_2\), with
\(|D|=\rho\in[1,k]\). Put \(p=k-\rho\). The third list is disjoint from
both first lists. Merging the first two independent vertices gives the
two disjoint terminal lists \(D,X_3\); Lemma~\ref{lem:pair} gives at least
\(k\rho\) distinct \(k\)-ranges, hence that lower bound on \(\tau^*\).
If \(\rho\ge p\), this is \(k\max(p,\rho)\). If \(0<\rho<p\), restrict
\(X_1\) to \(P_1=X_1\setminus X_2\). The blocks \(P_1,X_2,X_3\) are
disjoint and satisfy \(p<k<2p\). Their \(k+1\)-ranges are genuine
original ranges, so the packing from Theorem~\ref{thm:dense} extends by zero in the
same palette, giving \begin{equation}\label{eq:one-overlap-bound}
\tau^*(L)\ge k\max(k-\rho,\rho)\ge f(k).
\end{equation} The case \(\rho=k\) uses only the pair lemma; the case \(\rho=0\)
belongs to \eqref{eq:disjoint-list-bound}, not to the scope of \eqref{eq:one-overlap-bound}.

\subsection{Two pair intersections}\label{sec:two-intersections-and-simultaneous-compression}
\subsubsection{Two disjoint chains with fixed witnesses}\label{sec:two-disjoint-chains-with-fixed-witnesses}

Suppose \(\Lambda,Z\) are disjoint \(k\)-sets, and
\(D'\subseteq \Lambda,E'\subseteq Z\) are fixed nonempty sets. Consider the
union of the SDR range families of the systems \begin{equation}\label{eq:two-chain-systems}
(C_1,\ldots,C_r,D',Z),\qquad
(C_1,\ldots,C_r,\Lambda,E').
\end{equation} Order \(\Lambda,Z\) separately, putting \(D'\), respectively \(E'\), first.
Downward shifts inside a chain satisfy \eqref{eq:frozen-terminal}, as do shifts from an
external colour to either chain; these are the only \emph{admissible} shifts, and no shift
between the two chains is ever performed (a colour of \(Z\) lies in the terminal \(Z\) while a colour of \(\Lambda\) does not). Choose a total order putting both
chains before external colours and respecting the two chain orders; it is used only to measure progress, since every admissible shift moves a colour to a smaller rank. Each
actual row change strictly decreases the sum of colour ranks over the
clique rows. The sum is a nonnegative integer, so repeated admissible
shifts terminate. At termination no admissible shift changes any row, so each row meets each chain in a prefix and contains an external colour only if it contains all of \(\Lambda\cup Z\). Hence there are no external colours (a row of
size \(k\) could not contain all of \(\Lambda\cup Z\)), and every row is \begin{equation}\label{eq:canonical-prefix-rows}
C_i=\Lambda_{s_i}\cup Z_{k-s_i},\quad 0\le s_i\le k,
\end{equation} where subscripts denote prefixes. Row sizes and all four terminals in
\eqref{eq:two-chain-systems} stay fixed. This construction is made \textbf{separately for each
fixed witness pair} \(D',E'\); simultaneous minimization of all witness
pairs, or monotonicity of \(\tau^*\) under shifting, is not asserted.

\subsubsection{Constructive count}\label{sec:constructive-count}

\begin{lemma}[]\label{lem:chains}
Let \(k\ge2\) be an integer, \(r=k-2\), and let \(\Lambda,Z\)
be disjoint \(k\)-sets. Fix nonempty \(D'\subseteq\Lambda\) and
\(E'\subseteq Z\). For arbitrary exact-\(k\) rows
\(C_1,\ldots,C_r\), let \(\mathcal F\) be the union of the two full
SDR range families in \eqref{eq:two-chain-systems}. Then
\begin{equation}\label{eq:two-chain-count}
|\mathcal F|\ge1+k(k-1).
\end{equation}
\end{lemma}

\begin{proof}
It suffices by \eqref{eq:simultaneous-shift}--\eqref{eq:canonical-prefix-rows} to prove this for canonical rows. Let
\(d\) be the first element of \(D'\) in \(\Lambda\), and \(e\) the first of
\(E'\) in \(Z\). It suffices further to use the singleton terminals
\(d,e\). Let \(x\) be the number of pure \(Z\)-rows and \(y\) the number
of pure \(\Lambda\)-rows. Choose distinct representatives
\(c_i\in C_i\setminus\{d,e\}\), possible because every such row has at
least \(k-2=r\) colours. Put \[
R_0=\{c_1,\ldots,c_r,d,e\},\quad
\Lambda_{\mathrm{out}}=\Lambda\setminus R_0,\quad Z_{\mathrm{out}}=Z\setminus R_0,
\quad m=|\Lambda_{\mathrm{out}}|,\ n=|Z_{\mathrm{out}}|.
\] Since \(d,e\in R_0\), both \(m,n\ge1\), and \(m+n=k\). Fix
\(u_0\in \Lambda_{\mathrm{out}},v_0\in Z_{\mathrm{out}}\). The following are ranges in \eqref{eq:two-chain-systems}:

\begin{center}\small
\begin{tabularx}{\linewidth}{@{}p{.22\linewidth}Xr@{}}\toprule
Family & Construction & Number\\\midrule
Base & \(R_0\) & 1 \\
One colour from \(\Lambda_{\mathrm{out}}\) & \(R_0-d+u\), and \(R_0-c_i+u\) when
\(d\in C_i\) & \(m(r-x+1)\) \\
One colour from \(Z_{\mathrm{out}}\) & \(R_0-e+v\), and \(R_0-c_i+v\) when
\(e\in C_i\) & \(n(r-y+1)\) \\
Pure \(Z\) compensation & \(R_0-\{d,c_i\}+\{u,v_0\}\), \(C_i=Z\) &
\(mx\) \\
Pure \(\Lambda\) compensation & \(R_0-\{e,c_i\}+\{u_0,v\}\), \(C_i=\Lambda\) &
\(ny\) \\
\bottomrule\end{tabularx}\end{center}

For the second line, use terminals \(u,e\), and, when needed, replace
clique representative \(c_i\) by \(d\). For the third line use terminals \(d,v\); when a clique colour \(c_i\) is omitted, replace it by \(e\) in its row. For the fourth, use terminals \(u,e\) and replace
\(c_i\) by \(v_0\) in its pure row. For the fifth line use terminals \(d,v\), and replace the representative of the pure \(\Lambda\)-row by \(u_0\). Zero, one
and two outside colours distinguish the three main classes. In the
one-outside class the outside colour and omitted original colour recover
the range's specification. In particular, replacing \(c_i\)
records the unique omitted clique representative, not a choice of
which merger originally represented the range. In the two-outside class the omission of
\(d\) or \(e\) distinguishes the two sides; the omitted \(c_i\) then
determines the row. Thus no ranges counted are equal. The sum is
\[
1+m(r-x+1)+n(r-y+1)+mx+ny
=1+(m+n)(r+1)=1+k(k-1).
\]
For the prefix rows, precisely the \(x\) pure \(Z\)-rows omit \(d\),
and precisely the \(y\) pure \(\Lambda\)-rows omit \(e\); this
justifies the two one-outside counts. Since \(R_0\) contains \(d\)
and \(e\) and has size \(k\), each unused set is nonempty, and
\(m+n=|\Lambda\cup Z|-|R_0|=2k-k=k\). This argument also works with no clique rows
when \(k=2\), giving three ranges. \end{proof}

If exactly two independent-list intersections are nonempty, relabel so
they are \(X_1\cap X_2=D\) and \(X_2\cap X_3=E\). Then \(\Lambda=X_1,Z=X_3\)
are disjoint. The two systems \eqref{eq:two-chain-systems}, with \(D'=D,E'=E\), are exactly the
two possible merger systems. Every \(k\)-range uses two distinct colours
on the independent vertices and hence belongs to their union. Equation
\eqref{eq:two-chain-count} therefore gives \begin{equation}\label{eq:two-overlap-bound}
\tau^*(L)\ge |\mathcal U|\ge1+k(k-1)\ge f(k).
\end{equation}

\subsection{Three intersections and the three-anchor lemma}\label{sec:three-intersections-and-the-three-anchor-lemma}

\subsubsection{Atoms and admissible shifts}\label{sec:atoms-and-admissible-shifts}

Assume the triple intersection is empty and all three pair intersections
are nonempty. Set \[
A=X_1\cap X_2,\quad B=X_2\cap X_3,\quad C=X_1\cap X_3,
\quad (|A|,|B|,|C|)=(\alpha,\beta,\theta).
\] The six disjoint atoms give \[
X_1=A\dot\cup C\dot\cup P_1,\quad
X_2=A\dot\cup B\dot\cup P_2,\quad
X_3=B\dot\cup C\dot\cup P_3,
\] \begin{equation}\label{eq:triangle-private-sizes}
(|P_1|,|P_2|,|P_3|)
=(k-\alpha-\theta,k-\alpha-\beta,k-\beta-\theta).
\end{equation} Thus the three pair sums are at most \(k\); private atoms may be
empty. Write \(\Omega=X_1\cup X_2\cup X_3\),
\(N=|\Omega|=3k-\alpha-\beta-\theta\).

The merger systems have terminal pairs \((A,X_3),(B,X_1),(C,X_2)\).
Every \(k\)-range belongs to \textbf{at least one} of their SDR
families, because \(r\) distinct clique colours leave precisely two
independent colours, one used twice. Conversely every such SDR gives a
proper range. Merger types can overlap: for \(k=2\),
\(A=\{a\},B=\{b\},C=\{c\}\), the range \(\{a,b\}\) admits both
assignments \((a,a,b)\) and \((a,b,b)\). All unions below are
deduplicated.

Number the six terminal rows as \(A,X_3,B,X_1,C,X_2\). A colour's
signature is the set of terminals containing it:

\begin{longtable}[]{@{}ll@{}}
\toprule\noalign{}
Atom & Signature \\
\midrule\noalign{}
\endhead
\bottomrule\noalign{}
\endlastfoot
\(A\) & \(\{1,4,6\}\) \\
\(B\) & \(\{2,3,6\}\) \\
\(C\) & \(\{2,4,5\}\) \\
\(P_1\) & \(\{4\}\) \\
\(P_2\) & \(\{6\}\) \\
\(P_3\) & \(\{2\}\) \\
outside \(\Omega\) & \(\varnothing\) \\
\end{longtable}

A shift \(v\to u\) fixes all terminals exactly when the signature of
\(v\) is contained in that of \(u\). Choose anchors
\(d\in A,e\in B,\zeta\in C\), and put them first in their respective atom
orders. Apply all down-shifts within atoms, shifts from a private atom
to either incident overlap atom, and shifts from outside \(\Omega\) into
\(\Omega\). A total order with overlaps first, then privates, then
external colours makes the rank-sum potential strictly decrease. At
termination each row is an atomwise prefix. A positive private prefix
forces both incident overlap atoms to be full. There are no external
colours since \(N>k\), so an external colour would have an absent
admissible destination. Here \(2(\alpha+\beta+\theta)\le3k\)
follows by adding the three pair-sum constraints, so
\(N=3k-\alpha-\beta-\theta\ge3k/2>k\). The signatures ensure that
all selected shifts fix all six terminals; only clique rows change.

If a clique row \(C_i\) omits \(d\), it has no \(A\)-colour and no
\(P_1\)- or \(P_2\)-colour. Thus it is contained in
\(B\cup C\cup P_3=X_3\); both sets have size \(k\), so \(C_i=X_3\) and
contains \(e,\zeta\). If a row omits \(e\), it omits \(B,P_2,P_3\), lies in \(X_1\), and hence equals \(X_1\), containing \(d,\zeta\). If it omits \(\zeta\), the same argument with \(C,P_1,P_3\) gives \(X_2\), containing \(d,e\). Every canonical clique
row therefore contains at least two members of \(T=\{d,e,\zeta\}\), even
when some private atoms vanish. By Lemma~\ref{lem:shift} this compression never
increases \(|\mathcal U|\).

\subsubsection{The three-anchor count}\label{sec:the-three-anchor-count}

\begin{lemma}[]\label{lem:anchors}
Let \(k\ge3\) be an integer and \(r=k-2\). Let the \(k\)-sets
\(X_1,X_2,X_3\) have empty triple intersection and all three pair
intersections nonempty. Use the disjoint atoms and their sizes from
\eqref{eq:triangle-private-sizes}, and choose
\(d\in A,e\in B,\zeta\in C\). For any exact-\(k\) clique rows
\(C_1,\ldots,C_r\), if every row contains at least two of
\(d,e,\zeta\), then \begin{equation}\label{eq:three-anchor-count}
|\mathcal U|\ge1+(k-1)(N-k).
\end{equation} The clique rows may even contain colours outside \(\Omega\).
\end{lemma}

\begin{proof}
First suppose the rows admit an SDR \(S_{\rm a}=\{c_i\}_{i=1}^r\) outside
\(T\), and set \(W_{\rm a}=S_{\rm a}\cup T\), of size \(k+1\). All \(k+1\) sets \(W_{\rm a}-z\),
\(z\in W_{\rm a}\), are merger ranges. If \(z\in T\), use \(S_{\rm a}\) for the clique
and the two remaining anchors as terminals. Any two anchors form a valid
terminal pair for some merger. If \(z=c_i\), choose an anchor
\(h\in C_i\cap T\) for its row and use the other two anchors as
terminals.

For each \(u\in\Omega\setminus W_{\rm a}\), choose \(j\) with \(u\in X_j\) and
the opposite overlap anchor \(g\): take \(e,\zeta,d\) when \(j=1,2,3\),
respectively. In each row choose \(h_i\in(C_i\cap T)\setminus\{g\}\),
possible by the two-anchor hypothesis. We obtain the following
\(r+1=k-1\) ranges, with terminal colours \(u,g\): \[
S_{\rm a}\cup\{g,u\},\qquad
(S_{\rm a}-c_i)\cup\{h_i,g,u\}\quad(1\le i\le r).
\] They are distinct because the first contains all of \(S_{\rm a}\), while the
others omit the uniquely indexed \(c_i\). Each has exactly one colour
outside \(W_{\rm a}\), namely \(u\), so different \(u\)'s give disjoint groups
and none collides with a subset of \(W_{\rm a}\). Since
\(|\Omega\setminus W_{\rm a}|\ge N-(k+1)\), this yields the stronger bound \begin{equation}\label{eq:anchor-sdr-stronger-count}
|\mathcal U|\ge k+1+(k-1)(N-k-1)=2+(k-1)(N-k).
\end{equation}

If there is no SDR outside \(T\), each reduced row \(C_i\setminus T\)
has size at least \(k-3=r-1\). A nonempty proper subset of \(j\le r-1\) rows has union size at least \(r-1\ge j\), because any one reduced row has that many colours. The empty subset satisfies Hall with equality. Thus every proper subset satisfies Hall. Failure for all rows forces their union to
have size exactly \(r-1\); all reduced rows equal this set, every row
contains all three anchors, and all original rows equal a common
\(k\)-set \(J\supseteq T\). This reasoning includes \(r=1,k=3\): failure
means that the sole reduced row is empty. The set \(J\) itself is a merger range: choose the terminals
\(d,e\) from \((A,X_3)\) and use \(J\setminus\{d,e\}\) for
the \(r=k-2\) identical clique rows. Every remaining colour belongs
to every row, so this is a full SDR. For \(u\in\Omega\setminus J\), choose \(j,g\) as above.
For each \(z\in J\setminus\{g\}\), the set \[
J-z+u
\] is a merger range, by assigning the clique the \(k-2\) colours
\(J\setminus\{z,g\}\) and using terminals \(g,u\). For fixed \(u\) these
\(k-1\) ranges have different omissions. Different \(u\)'s are
distinguished by their unique colour outside \(J\). Also \(J\) is
separate. As \(|\Omega\setminus J|\ge N-k\), \eqref{eq:three-anchor-count} follows. \end{proof}

\subsubsection{The numerical threshold}\label{sec:the-numerical-threshold}

Each individual merger and Lemma~\ref{lem:pair} give \(k\alpha,k\beta,k\theta\)
ranges. Compressing the union and applying \eqref{eq:three-anchor-count} gives, for \(k\ge3\), \begin{equation}\label{eq:triangle-threshold}
|\mathcal U|\ge
\max\{k\alpha,k\beta,k\theta,\ 
1+(k-1)(2k-\alpha-\beta-\theta)\}.
\end{equation} Let \(h=\lceil k/2\rceil\). If one overlap size is at least \(h\),
\eqref{eq:triangle-threshold} implies \(|\mathcal U|\ge kh\). Otherwise all three sizes are at most
\(h-1\). If \(k=2m\), their sum is at most \(3m-3\); the last term of
\eqref{eq:triangle-threshold} exceeds \(kh=2m^2\) by at least \(5m-2>0\). If \(k=2m+1\), their
sum is at most \(3m\); the excess over \(kh=(2m+1)(m+1)\) is at least
\(m>0\). These are identities and inequalities for all feasible
integers, not conclusions of a finite scan.

For \(k=2\), the three overlaps are singletons and the private atoms are
empty. With no clique vertices, the three two-colour ranges give
\(|\mathcal U|=3\), as well as the bound \eqref{eq:triangle-threshold} directly.

\section{The Global Lower Bound}\label{sec:global-fractional-bound}

\begin{proof}[Proof of Theorem~\ref{thm:global}]
If \(X_1\cap X_2\cap X_3\ne\varnothing\), colour all three independent
vertices with a common colour \(c\). Choose distinct clique colours
avoiding \(c\), possible because each remaining row has size
\(k-1>r-1\). This gives a range of size \(k-1\); thus
\(\tau^*=\kappa=+\infty\).

If the triple intersection is empty, the number of nonempty pair
intersections is \(0,1,2\), or \(3\). Sections~\ref{sec:zero-and-one-pair-intersection},
\ref{sec:two-intersections-and-simultaneous-compression} and
\ref{sec:three-intersections-and-the-three-anchor-lemma} cover all four
cases for \(k\ge3\). For \(k=2\), no clique rows occur. If all lists are
disjoint, there are eight three-colour ranges; a two-colour blocker lies
in at most two of them, so weights \(1/2\) give mass four. If exactly
one pair intersects, an overlap of size two gives four forced pairs by
Lemma~\ref{lem:pair}. An overlap of size one gives two forced pairs and two further
three-colour ranges using the two private colours; putting weight
\(1/2\) on the latter gives total three, since none contains a forced
pair. For that last load check, write the lists as
\(\{d,x\},\{d,y\},\{z,w\}\), with all five colours distinct.
The forced pairs are \(\{d,z\},\{d,w\}\), and the additional ranges
are \(\{x,y,z\},\{x,y,w\}\). Only \(\{x,y\}\) can lie in both
additional ranges, and it receives load \(1/2+1/2=1\). No forced range is
contained in either additional range, so a blocker equal to a forced
range has load exactly \(1\); every other blocker has load at most \(1\).
If exactly two pairs intersect, the independent lists have the
form \(\{d,x\},\{d,e\},\{e,z\}\) with distinct \(d,e,x,z\); there are
three forced pairs. If all three pairs intersect and the triple intersection is empty, the
lists are \(\{a,b\},\{a,c\},\{b,c\}\) with distinct \(a,b,c\). Giving
two vertices the common colour \(a\), \(b\) or \(c\) produces the three forced pairs
\(\{a,b\},\{a,c\},\{b,c\}\), so there are three. If the triple intersection is nonempty, \(\tau^*(L)\) is infinite, as shown above. Thus \eqref{eq:fractional-dual} or \eqref{eq:forced-ranges} gives
\(\tau^*(L)\ge f(k)\) in every case. In fact every finite \(k=2\) case just enumerated has
\(\tau^*(L)\ge3\). This stronger small-case observation will give
\(\kappa_0=3\), rather than merely the general lower bound
\(f(2)=2\). This proves Theorem~\ref{thm:global}. \end{proof}

\section{The Upper Family and the Transfer to the Ohba Number}\label{sec:upper-and-transfer}
\subsection{A family with \(f(k)+1\) blockers}\label{sec:a-family-with-fk1-blockers}

\begin{proposition}[An assignment with exactly \(f(k)+1\) blockers]
\label{prop:upper-family}
For every integer \(k\ge2\), there is an exact-\(k\) assignment
on \(Q_k\) with \(\kappa(L)=\tau^*(L)=1+f(k)\).
\end{proposition}
{\revcolor \emph{Attribution.} For \(k\ge3\) the assignment of the proof below
(parameters \eqref{eq:extremal-parameters}) is the extremal family of
\cite[Theorems~8--9]{Cano2026}; see the substitution in
Section~\ref{sec:integer-thresholds-and-asymptotics}. The part established
here is \eqref{eq:extremal-range-family}--\eqref{eq:extremal-cover-value}:
\(\mathcal U\) is exactly the set of \(k\)-ranges, each member is its own
unique contained \(k\)-blocker, so the fractional and integral optima
coincide with \(|\mathcal U|\).
}\begin{proof}
For every \(k\ge2\), put \(m=\lfloor k/2\rfloor\),
\(h=\lceil k/2\rceil\). In \eqref{eq:triangle-private-sizes} choose \begin{equation}\label{eq:extremal-parameters}
\alpha=\beta=m,\qquad \theta=h,\qquad
P_1=P_3=\varnothing,\qquad |P_2|=k-2m.
\end{equation} Let every clique row be \(J=B\cup C\), a \(k\)-set; the independent colours outside \(J\) form \(A\cup P_2\), of size \(h\). Every merger
terminal pair has at least one element in \(J\). A clique basis is any
\((k-2)\)-subset of \(J\). Hence the only possible \(k\)-ranges are \begin{equation}\label{eq:extremal-range-family}
\mathcal U=\{J\}\ \cup\
\{J-z+u:\ z\in J,\ u\in A\cup P_2\}.
\end{equation} All occur. The range \(J\) uses one element of \(B\) and one of \(C\)
as terminals. For \(u\in A\), the merger \(12\) lets its other terminal
be any element of \(J\setminus\{z\}\). If \(u\in P_2\), then \(k\) is
odd and at least three, so \(|C|=h\ge2\); choose a member of
\(C\setminus\{z\}\) for merger \(13\).

Every larger proper range contains one of \eqref{eq:extremal-range-family}. To verify this directly,
take a colouring with three distinct independent colours. The third
independent colour lies in \(J\). If there are no independent colours
outside \(J\), the whole range is contained in \(J\), impossible for a
\((k+1)\)-range. If precisely one is outside \(J\), the range contains
\(J\), hence a member of \(\mathcal U\). If two are outside \(J\), they must be
the colours of independent vertices 1 and 2, and the first lies in
\(A\). Recolour vertex 2 with that \(A\)-colour; the resulting
\(k\)-range is contained in the original one. These cases also show
explicitly that there is no private range avoiding every merger blocker.
Since every member of \(\mathcal U\) forces its own blocker and \(\mathcal U\) covers all
ranges, \begin{equation}\label{eq:extremal-cover-value}
\tau^*(L)=\kappa(L)=|\mathcal U|=1+kh.
\end{equation} For \(k=4\), \eqref{eq:extremal-parameters} gives nine ranges in \(\mathcal U\), disproving a putative
triangle bound \(k(k-1)+1=13\).
The count \(|\mathcal U|=1+kh\) counts sets: a range different from
\(J\) has exactly one colour \(u\) outside \(J\), and its missing
colour \(z\) is determined by its intersection with \(J\). Thus the
\(kh\) pairs \((z,u)\) give distinct ranges.
\end{proof}

\subsection{Transfer and existence of the minimum}\label{sec:transfer-and-existence-of-the-minimum}

\begin{proof}[Proof of Theorem~\ref{thm:transfer}]
For \(t\ge0\), set \(k=t+2\). The graph \(K_t\vee K_{3,b}\) is obtained
from \(Q_k\) by adding \(b\) mutually nonadjacent vertices, each
adjacent to every core vertex. For a fixed assignment, a core colouring
with range \(R\) extends exactly when every added vertex has a colour
outside \(R\), equivalently no added list is a subset of \(R\).

An added list with a colour outside the core palette is never contained
in a core range. Removing such irrelevant lists from a supposed
obstruction leaves a cover by at most \(b\) distinct \(k\)-blockers.
Repeated lists do not increase this number. Conversely, a finite cover
of \(q\le b\) blockers gives a bad full assignment by using these as
added lists and repeating one blocker to fill the remaining vertices. A
finite cover is nonempty since the core has a proper colouring. Thus
this converse also allows \(q=b\).

The set of finite values of \(\kappa(L)\) is nonempty by \eqref{eq:extremal-cover-value}. It is a
set of positive integers and has a minimum attained by some assignment,
regardless of palette size. Define that value to be \(\kappa_t\). The
two preceding directions prove \begin{equation}\label{eq:exact-extension}
K_t\vee K_{3,b}\text{ is }(t+2)\text{-choosable}
\iff b<\kappa_t.
\end{equation} Assignments with lists of size at least \(k\) may be shrunk
independently to exact \(k\)-sets; thus \eqref{eq:exact-extension} is the usual choosability
statement, not a weakened version. Equality \(b=\kappa_t\) is on the
nonchoosable side. In quantifier form, if \(b<\kappa_t\), no core
assignment admits a cover using the at most \(b\) added lists;
hence every full assignment has an extendable core colouring.
{\revcolor If \(b\ge\kappa_t\), choose an assignment \(L\) attaining the minimum
\(\kappa_t\) and place its cover on the added vertices, repeating a cover
member as needed. Every core colouring then fails to extend, so a bad
assignment for the join \emph{exists}. This is an existence statement:
the proof selects a minimiser and does not construct one. An explicit
bad assignment is available for \(b\ge f(t+2)+1\), since by
Proposition~\ref{prop:upper-family} the assignment with parameters
\eqref{eq:extremal-parameters} has \(\kappa=f(t+2)+1\le b\). At the
unresolved endpoint \(b=f(t+2)\) the argument yields a bad assignment only
if \(\kappa_t=f(t+2)\), which is left open
(Section~\ref{sec:boundaries-and-open-exact-questions}).}

If a graph is \(k\)-choosable, its join with one new universal vertex is
\((k+1)\)-choosable: choose the new vertex's colour and delete it from
all old lists. Hence success in \eqref{eq:exact-extension} persists as \(t\) increases.
Theorem~\ref{thm:global} and \eqref{eq:extremal-cover-value} now give \begin{equation}\label{eq:consecutive-blocker-bounds}
f(t+2)\le\kappa_t\le f(t+2)+1.
\end{equation}

\subsection{Integer thresholds and asymptotics}\label{sec:integer-thresholds-and-asymptotics}

For \(b\ge3\), \eqref{eq:exact-extension}--\eqref{eq:consecutive-blocker-bounds} imply \begin{equation}\label{eq:integer-ohba-thresholds}
\max_{\substack{k\ge2\\f(k)+1\le b}}(k-1)
\le \tau_0(3,b)
\le \min_{\substack{k\ge2\\f(k)>b}}(k-2).
\end{equation} The left index is \(k-1\), because failure at \(t=k-2\) forces the
least successful integer \(t\) to be at least \(k-1\). For \(k\ge3\),
the lower-threshold implication
\(b\ge f(k)+1\Rightarrow\tau_0(3,b)\ge k-1\) also follows from
\cite[Theorems 8--9]{Cano2026}, by setting \(s=0,a=3,l=k-1\): the even case uses
Theorem 8, and the odd case uses Theorem 9, whose subtractive binomial
term is zero. Explicitly, for even \(k\) Theorem~8 has
\(q=k/2\) and threshold
\[
\binom{k}{k}+\binom{k}{k-1}\frac{k}{2}=1+f(k).
\]
For odd \(k=2m+1\ge3\), Theorem~9 has
\(q=m\), its auxiliary \(u=m\), and \(l=2m\). Its threshold is
\[
\binom{k}{k}+\binom{k}{k-1}(m+1)-\binom{m}{2m}
=1+k(m+1)=1+f(k).
\]
The stated restrictions \(l\ge2\), \(a>\sigma+2\), and \(b\ge a\)
are satisfied. The source uses \(s\) for our \(\sigma\); the
substitution here sets that source parameter to zero. Thus this side of \eqref{eq:integer-ohba-thresholds} {\revcolor coincides with the published
result of \cite{Cano2026}.} The complementary universal upper bound is supplied by the stronger
fractional blocker lower bound in Theorem~\ref{thm:global}. For the upper bound in \eqref{eq:ohba-closed-form}, choose \(k=\lfloor\sqrt{2b}\rfloor+1\).
Then \(f(k)\ge k^2/2>b\). For the lower bound when \(b\ge9\), put
\(M=\lfloor\sqrt{2b-2}\rfloor\) and \(k=M-1\ge3\). Then \[
f(k)\le k(k+1)/2=(M-1)M/2\le b-1.
\] Substituting into \eqref{eq:integer-ohba-thresholds} proves \eqref{eq:ohba-closed-form}, and hence \[
\tau_0(3,b)=\sqrt{2b}+O(1)=\Theta(\sqrt b).
\] The sharper integer bounds are \eqref{eq:integer-ohba-thresholds}; \eqref{eq:ohba-closed-form} is only a convenient
closed-form consequence. For \(b=1,2\), the value is zero: the star is
2-choosable, and \(K_{3,2}\) is covered by the elementary \(k=2\)
analysis, which gives \(\kappa_0=3\).
To see the star case directly, choose any colour for its centre;
each leaf has at least one remaining colour from its two-element
list and can be coloured independently. For \(K_{3,2}\), the strict
criterion \(2<\kappa_0=3\) gives 2-choosability.

\end{proof}

\section{Concluding Remarks and Open Problems}\label{sec:boundaries-and-open-exact-questions}

The complete \(k=2\) classification above proves \(\kappa_0=3=f(2)+1\).
For general \(t\), \eqref{eq:consecutive-blocker-bounds} leaves at most two consecutive values. If \(b\)
is not a value of \(f(k)\), the two bounds in \eqref{eq:integer-ohba-thresholds} coincide. At
\(b=f(k)\), the answer can be \(k-2\) or \(k-1\), according to which
endpoint in \eqref{eq:consecutive-blocker-bounds} occurs.
The proof excludes equality \(\tau^*=f(k)\) in several infinite
\textbf{classes of assignments}, not in an infinite family of all
parameters \(k\). For even \(k\), the zero-intersection packing gives
\(f(k)+k\). The two-intersection bound is strictly larger than \(f(k)\)
for \(k\ge4\). The residual triangle case in Section~\ref{sec:the-numerical-threshold} is also strict. In the
one-intersection case only overlap \(\rho=k/2\) for even \(k\), or
\(\rho\in\{(k-1)/2,(k+1)/2\}\) for odd \(k\), can evade strictness of
\eqref{eq:one-overlap-bound}. The remaining triangle boundary cases and these one-intersection
cases are not classified here. No endpoint is eliminated for an infinite
family of unrestricted \(t\) by the arguments supplied.
The established asymptotic answers the growth question in \cite[]{Cano2026} for
\(a=3,s=0\), within the scope of the arguments above; it does not
address arbitrary \(a,s\), exact boundary values in general, or the
separate generalized Ohba parameters.

The immediate remaining task is to decide which endpoint
\(\kappa_t\in\{f(t+2),f(t+2)+1\}\) occurs for \(t\ge1\).
It is unresolved by this manuscript. 
Classifying assignments
whose fractional cover reaches the lower bound could distinguish
the endpoints, but a classification is not established here.

Two further research directions, rather than claims of known open
status, are to seek suitable range-packing lemmas for
\(K_{k-2}\vee\overline{K_a}\) with a larger fixed independent part,
and to determine whether frozen-terminal compression can treat
appropriate relaxations of the Ohba parameter. Their graph order,
chromatic threshold, and admissible range sizes must first be
specified; the present proof cannot be transferred merely by
replacing the numeral three. In particular, no result for general
\(a\) or positive \(\sigma\) follows from our
theorem as stated. It is also natural to examine wider families of
SDR unions for which a terminal-preserving shift or a fractional
packing gives useful bounds. 

\section*{Statements and Declarations}\label{sec:research-directions}
The authors declare that no funds, grants, or other support were received during the preparation of this manuscript.
The authors have no relevant financial or non-financial interests to disclose. All authors contributed to the study conception,  design, and material preparation. 

\section*{Data Availability}

Data sharing is not applicable to this article as no
datasets were generated or analysed during the current study.

\end{document}